\documentclass[12pt,a4paper]{amsart}
\usepackage{amscd,amsmath,amssymb}
\usepackage{fullpage}
\usepackage{mathrsfs,epsfig}
\usepackage{enumitem}
\usepackage{graphicx}
\usepackage[T1]{fontenc}
\usepackage[english]{babel}
\usepackage{xcolor}
\usepackage{comment}
\usepackage{cancel}
\usepackage[normalem]{ulem}

\theoremstyle{plain}
\newtheorem{theorem}{Theorem}[section]
\newtheorem{lemma}[theorem]{Lemma}
\newtheorem{proposition}[theorem]{Proposition}
\theoremstyle{definition}
\newtheorem{definition}[theorem]{Definition}
\newtheorem{example}[theorem]{Example}
\newtheorem{remark}[theorem]{Remark}
\newtheorem{corollary}[theorem]{Corollary}

\numberwithin{equation}{section}

\def\Proof{\removelastskip\vskip\baselineskip\noindent{\it Proof.\ }\ignorespaces}

\newcommand{\m}{{\:\rightrightarrows\:}}

\newcommand{\DAc}[1]{}
\newcommand{\MMc}[1]{}
\newcommand{\MGc}[1]{}

\newcommand{\K}{{\mathcal K}}

\newcommand{\R}{{\mathbb R}}

\newcommand{\N}{{\mathcal N}}

\newcommand{\conv}{\operatorname{co}}

\newcommand{\dom}{\operatorname{dom}}
\newcommand{\fix}{\operatorname{fix}}
\newcommand{\gph}{\operatorname{gph}}
\newcommand{\rg}{\operatorname{rg}}
\newcommand{\inte}{\operatorname{int}}

\def\a{\langle}
\def\c{\rangle}

\begin{document}

\title{Approximable set-valued selections}
\date{}

\author[G. Infante]{Gennaro Infante}
\address{Gennaro Infante, Department of Mathematics and Computer Science, University of Calabria, Italy}
\email{gennaro.infante@unical.it}

\author[D. Scopelliti]{Domenico Scopelliti}
\address{Domenico Scopelliti, Department of Economics, Statistics and Finance, University of Calabria, Italy}
\email{domenico.scopelliti@unical.it}

\begin{abstract}
In the study of problems formulated via set-valued maps such as equilibria, fixed-point problems and differential inclusions, the involved maps may exhibit pathological behavior, that is, undesirable properties.
Nevertheless, it is often sufficient to restrict attention to suitable selections that exhibit desirable properties in terms of both continuity and values.
Starting from the pioneering works of A. Cellina on the $\epsilon$-approximate selections, this paper introduces and analyzes new classes of set-valued maps well-suited for moving toward the applications under minimal requirements.  
Within this framework, we also construct a  degree function with the related properties:
as a first application, we investigate the existence of solutions to a suitable differential inclusion problem.
\end{abstract}


\maketitle

\section{Introduction}

With \emph{selection problem}, we refer to a problem of finding a map whose graph is contained in the graph of a given set-valued map; see, e.g., \cite{AuCe84}.
For any set-valued map with nonempty domain, the Axiom of Choice guarantees the existence of selections: 
however, they may have no additional useful properties. 
Thus, a fundamental question in set-valued analysis is to determine under which assumptions
a set-valued map admits a selection (either single-valued or set-valued) with desirable properties for certain mathematical problems/applications.
In this spirit, starting from a lower semicontinuous set-valued map with suitable properties, E. Michael provided a series of results on the existence of both continuous single-valued and upper semicontinuous set-valued selections;
recently, in \cite{AuPeRiSc25}, new versions of such results have been proved for set-valued maps with not necessarily convex values. 
In contrast, for upper semicontinuous set-valued maps, it is not possible in general to guarantee the existence of continuous single-valued selections, as illustrated by the classic example
$$
T: \R \m \R \ \text{ defined as }\ T(x)=\begin{cases}
\{1\} \ \ \ \ \ \ \ \text{ if } x>0\\
[-1,1]  \ \ \ \text{ if } x=0\\
\{-1\} \ \: \ \ \ \text{ if } x<0
\end{cases}.
$$
This limitation motivated the introduction and the study of the $\epsilon$-approximate selections starting from the pioneering works of A. Cellina; 
see, e.g., \cite{Ce69, DeMy86, GoLa94}. 
Furthermore, over the last decades, the existence of suitable set-valued selections has had a significant impact on variational analysis, fixed-points and equilibrium theory; 
see, e.g., \cite{La91,Sc15,Sc22} for fixed-points/equilibria and \cite{AuGiMiSc25,CaCoGa25} for suitable cone-valued maps.

In light of all these aspects, in this paper we aim to go further:
our goal is to identify suitable assumptions that provide a unifying and comprehensive framework for such problems.
To this end, our key tools are the introduction of new classes of set-valued maps, \emph{submap-approximable} and \emph{$\conv$-submap approximable}, in combination with a certain weakened compactness-like property, the \emph{$\epsilon$-diagonally compactness}.
In particular, the combination of these properties does not necessarily imply that the considered set-valued map (or its selections) has to be upper semicontinuous with compact convex values (see Example \ref{Example4}).
On this basis, we move toward topological degree theory and define a \emph{degree function $D_s$} on a new domain that nevertheless retains the classical properties.
Within this framework, we prove a modified version of the famous Leray-Schauder theorem of the alternatives:
in order to support it with a not too technical application, we analyze a suitable second-order
autonomous differential inclusion subject to homogeneous Dirichlet boundary conditions.

The paper is organized as follows.
In Section \ref{Section2}, after recalling some preliminary notions and results from set-valued analysis, we introduce our classes of set-valued maps, with the related properties and illustrative examples.
In particular, in Subsection \ref{Section2.3},  we establish some sufficient conditions and, at the same time, examine their connection with existing properties in the literature.
This also leads us to a modified version of the classical Himmelberg/Kakutani fixed-point theorem.
Instead, Section \ref{Section3} is devoted to the construction of a degree function in the spirit of the Cellina and Lasota \cite{CeLa69}:
to conclude with an illustrative example, Subsection \ref{Section3.2} focuses on the existence of solutions to a suitable boundary value problem whose right-hand side has potentially bad behavior.
Finally, Section \ref{Section4} concludes the paper and briefly presents some possible future developments.


\section{Approximable set-valued selections}\label{Section2}
In this section, we analyze two classes of set-valued maps with desirable properties and their relative connections.
In doing this, we firstly recall some notation, preliminary definitions and properties from set-valued analysis; 
for further details, see \cite{HuPa97}.


\subsection{Preliminary notions and results}
Let $Z$ be a topological space: 
given $D \subseteq Z$ nonempty, $\overline{D}$, $\inte D$ and $bd\:D$ denote its closure, interior and boundary, respectively;
if in addition $Z$ is a vector space, $co\: D$ denotes the convex hull of $D$.
In general, the convex hull of a compact subset of an infinite-dimensional topological
vector space need not be a compact set;
instead, in a completely metrizable locally convex space, the closed convex hull of a compact set is compact.
Now, let $X$ be a topological space, $Y$ a topological vector space, and $T:X \rightrightarrows Y$ a set-valued map:
the domain of $T$ is $\dom T :=\{x\in X: T(x)\neq\emptyset\}$, its graph is $\gph T :=\{(x,y)\in X \times Y:y\in T(x)\}$, its range is $\rg T=\{y \in Y: (x,y) \in \gph T\}$ and its fixed point set is  $\fix T :=\left\{x\in X: x\in T(x)\right\}$. We denote by $co\: T: X\rightrightarrows Y$ the convex hull of $T$ defined, for all $x\in X$, by $co\: T(x) = co\:(T(x))$;
similarly, we denote by $\overline{T}: X \rightrightarrows Y$ the closure of $T$, with $\overline{T}(x) = \overline{T(x)}$ for all $x \in X$.
We use the notation $\mathcal{N}(x)$ to denote the family of all the open neighbourhoods of $x \in X$:
in this way, $T$ is said to be
\begin{itemize}
    \item \textit{upper semicontinuous} at $x\in X$ if for every open set $V\subseteq Y$, with $T(x) \subseteq V$, there exists $U \in \mathcal{N}(x)$ such that $T(x')\subseteq V$, for each $x' \in U$; 
    
    \item \textit{lower semicontinuous} at $x \in X$ if for every open set $V\subseteq Y$, with $V\cap T(x)\neq \emptyset$, there exists $U\in \mathcal{N}(x)$ such that $T(x')\cap V \neq \emptyset$, for each $x' \in U$; 

    \item \emph{closed} if $\gph  T$ is closed in $X\times Y$; 

    \item \emph{compact} if the closure of its range is compact.

\end{itemize}
According to the closed graph theorem, a set-valued map $T$ with compact Hausdorff range space is closed if and only if it is upper semicontinuous with closed values.

Unless otherwise specified, from now on we work in a metric framework:
let $X$ be a metric vector space and $D,C\subset X$, the distance of $x \in X$ from $D$ is denoted by $d(x,D)= \inf \{d(x,a): a \in D\}$ (with $d(x,\emptyset)=+\infty$) and the \emph{separation} (or excess) of $C$ from $D$ by $d^*(C,D)=\sup \{d(x,D): x \in C\}$;
moreover, if $Y$ is also a metric space, $X \times Y$ is a metric space with $d((x_1,y_1),(x_2,y_2))= \max \{d(x_1,x_2), d(y_1,y_2)\}$.
Given $\epsilon >0$, an open ball centered in $x$ of radius $\epsilon$ is denoted by $B(x,\epsilon):=x+\epsilon B$ and an open $\epsilon$-expansion of $D$ by $B(D,\epsilon):=D+\epsilon B=\{y \in X: d(y,D) <\epsilon\}$:
in this way, $d^*(C,D)=\inf \{\epsilon >0: C \subseteq D+ \epsilon B\}$.
 A nonempty valued set-valued map $T:X \m Y$ is said to be
\begin{itemize}
    \item \textit{h-upper semicontinuous} at $x\in X$ if for every $\epsilon >0$ there exists $\delta>0$ and $x+\delta B$ such that $$d^*(T(x'),T(x))< \epsilon\ \ \text{ for all }\ x' \in x+\delta B\ \ (\text{or also }\ T(x+\delta B)\subset T(x)+\epsilon B).$$
\end{itemize}
If $T$ is upper semicontinuous, then it is h-upper semicontinuous \cite[Proposition 1.2.61]{HuPa97}; 
in general, the converse does not hold  \cite[Example 1.2.62]{HuPa97}.
For instance, if $X$ is an infinite-dimensional normed space and $\epsilon>0$ fixed, then $T:X \m X$ defined as $T(x)=x+\epsilon \overline{B}$ is h-upper semicontinuous but not upper semicontinuous (notice that it has no compact values).
However, if $T$ has compact values, then $T$ is upper semicontinuous if and only if $T$ is h-upper semicontinuous \cite[Theorem 1.2.68]{HuPa97}. 

\begin{lemma}\label{lemma1}
Let $T:X \m Y$ be nonempty valued.
Then, the following holds.
    \begin{enumerate}
    \item If $T$ is h-upper semicontinuous with closed values, then $T$ is closed \cite[Proposition 1.2.63]{HuPa97}.
    \item $T$ is  h-upper semicontinuous if and only if $\overline{T}$ is \cite[Proposition 1.2.70]{HuPa97}.
    \item If  $T$ is  h-upper semicontinuous, then so are $\conv T$ and $\overline{\conv} T$ \cite[Proposition 1.2.71]{HuPa97}.
 \end{enumerate}
\end{lemma}

Let $\mathcal{B}$ be a family of bounded subsets of a Banach space $X$: 
if $D \in \mathcal{B}$ and $\overline{D}$ is not compact, then $D$ is not totally bounded, that is, there exists an $\epsilon >0$ such that $D$ cannot be covered by a finite number of $\epsilon$-balls.
In this framework, the \emph{Hausdorff measure of noncompactness} is a map $\alpha: \mathcal{B}\rightarrow \mathbb{R}_+$ defined as
$$
\alpha(D)=\inf\{\epsilon >0: D \text{ can be covered by finitely many balls of radius } \epsilon\};
$$
in particular, $\alpha(D)=0$ if and only if $\overline{D}$ is compact, $\alpha(\overline{\conv}D)=\alpha(D)$, $\alpha(\lambda D)=|\lambda|\alpha(D)$ and $\alpha(D_1+D_2) \leq \alpha(D_1) + \alpha(D_2)$, and $D_1 \subseteq D_2$ implies $\alpha(D_1) \leq \alpha(D_2)$.
Notice that, if $D=\{x_n\}$, then $\alpha$ is invariant under the removal of finitely many initial terms.
Now, let $Y$ be another Banach space, $\alpha$ be the measure of noncompactness for both $X$ and $Y$, and $T:X \m Y$ with nonempty closed values:
$T$ is said to be $\alpha$-condensing if it maps bounded sets into bounded sets and, for each bounded set $D\subseteq X$ such that $\alpha(D)>0$, one has $\alpha(T(D)) < \alpha(D)$.


\subsection{The new classes}

A \emph{selection} of $T$ is a globally-defined submap $G:X \m Y$ such that 
$$\gph G \subseteq \gph T$$
that is, $G(x) \subseteq T(x)$ ($G(x) \in T(x)$ if $G$ is single-valued) for each $x \in X$:
in this paper, unless otherwise specified, we always consider submaps with nonempty values.
 A series of results on the existence of continuous selections starting from lower semicontinuous set-valued maps with desirable properties was proved by Michael;
instead, in general,  it is not possible to guarantee the existence of continuous selections for the upper semicontinuous case.

For this case, Cellina proved \cite{Ce69} that, under suitable assumptions on the set-valued map $T$, for each $\epsilon>0$ there exists a continuous $g_\epsilon:X \rightarrow Y$ such that
$$
d^*(\gph g_\epsilon, \gph T)<\epsilon \ \ \ \text{and}\ \ \ \rg g_\epsilon\subseteq \conv \rg T.
$$
By using this concept, in \cite{GoLa94}, G\'orniewicz and Lassonde considered the class of \emph{approximable set-valued maps}, as a unified approach to different well-known approximation results and fixed-point problems:
in particular, $T$ is said to be \emph{approximable} provided that
\begin{itemize}
    \item[i)] $T$ is upper semicontinuous with compact values;
    \item[ii)] for each $\epsilon >0$, there exists a continuous $g_\epsilon :X \rightarrow Y$ such that $d^*(\gph g_\epsilon, \gph T)<\epsilon$, called \emph{$\epsilon$-approximation of $T$.}
\end{itemize}

Notice that, in contrast to the assumptions in Cellina's approximation theorems, the property of approximability of $T$ does not necessarily require the convexity of its values:
for example, let 
\begin{center}
    $X=[-1,1]$, $Y=\mathbb{R}$ and
    $T(x)=\{x,-x\}$. 
\end{center}
At the same time, notice that, in \cite[Definition 1.7 and Proposition 1.8]{GoLa94}, the authors proposed and related (among them) different classes of set-valued maps enjoying the property i) both in a convex-valued context (for instance, \cite{La90}) and not (contractible values, etc). 
Now, independently of the assumptions on the values, we want to emphasize that the upper semicontinuity of $T$ could be too demanding:
for instance, if $T$ has conic values as in the following classical case.

\begin{example}\label{NormalOp}
    Let $L:\mathbb{R}^n \m \mathbb{R}^n$ be lower semicontinuous with nonempty convex values such that $x \notin \inte L(x)$ for all $x \in \mathbb{R}^n$, and $T:\mathbb{R}^n \m \mathbb{R}^n$ be defined as
$$
T(x)=\{x^* \in \mathbb{R}^n: \a x^*, y-x\c \leq 0 \ \ \ \forall y \in L(x)\}.
$$
Due to the unboundedness of its values, $T$ is outside the class of approximable set-valued maps;
however, if one considers its truncated cone-valued submap defined by $G(x)=\conv (T(x) \cap bd\:\overline{B})$ as a selection, then $G$ belongs to the class being upper semicontinuous with nonempty compact convex values (see also \cite[Theorem 4.9]{AuGiMiSc25} for the counterpart in Banach spaces).
\end{example}

Motivated by the previous observations and, more generally, to capture the study of set-valued maps with possible ``bad behaviours'' in terms of both continuity and values, we propose the following classes and, in the sequel, we will provide different applications/motivations for them.

\begin{definition}\label{def1}
 A set-valued map $T:X \m Y$ is said to be \emph{submap approximable} if there exists $G:X \m Y$ such that
\begin{itemize}
    \item[i')] $G$ has closed graph, with $\gph G \subseteq \gph T$;
    \item[ii')] for each $\epsilon >0$, there exists an $\epsilon$-approximation $g_\epsilon$ of $G$.
\end{itemize}
\end{definition}

\begin{definition}\label{defcosubmap}
 A set-valued map $T:X \m Y$ is said to be \emph{$\conv$-submap approximable}  if there exists $G:X \m Y$ such that
\begin{itemize}
    \item[i'')] $\conv G$ has closed graph, with $\gph \conv G \subseteq \gph T$;
    \item[ii')] for each $\epsilon >0$, there exists an $\epsilon$-approximation $g_\epsilon$ of $G$.
\end{itemize}
\end{definition} 
Notice that, in Definition \ref{defcosubmap}, we only replace $i')$ with $i'')$ in the definition of submap approximable.
\begin{remark}
  If $T$ is approximable in the G\'orniewicz-Lassonde sense, then it is submap approximable;
  instead, the converse does not hold (see, e.g., Example \ref{NormalOp}), also in the case of $T=G$ since closedness of the graph need not give upper semicontinuity when the closure of the range is not compact, as Example \ref{Example4} illustrates.
  Notice that, if we focus on the class of $\conv$-submap approximables with $g_\epsilon: X \rightarrow \conv \rg G$, we are still in the framework of Cellina's approximations:
  indeed, for a suitable selection $G$ of $T$ and any $\epsilon >0$
  $$
  d^*(\gph g_\epsilon, \gph G)<\epsilon \ \ \ \text{and}\ \ \ \rg g_\epsilon\subseteq \conv \rg G.
  $$
In this light, we recall that $\rg \conv G \subseteq \conv \rg G$ being that
$$
\forall x \in X \ \ G(x)\subseteq \rg G \implies\conv G(x) \subseteq\conv \rg G \implies \bigcup_{x \in X} \conv G(x) \subseteq \bigcup_{x \in X} \conv \rg G;
$$
in general, the converse does not hold (for example, consider $G(x)=[0,1] \cup [2,3]$ if $x \in [0,1[$ and $G(x)=[5,6]$ if $x \in [1,2]$).
\end{remark}

As a direct consequence of Definitions \ref{def1} and \ref{defcosubmap} combined with the known results previously quoted in Lemma \ref{lemma1}, we get the following relations.

\begin{proposition}\label{prop1}
Let $G,T:X \m Y$ such that $\gph G \subseteq \gph T$ and $G$ has property ii'). 
\begin{enumerate}
    \item If $G$ is h-upper semicontinuous with closed values, then $T$ is submap approximable; 
    in addition, if $G$ has also convex values, then  $T$ is $\conv$-submap approximable. 
    
    \item If $G$ is h-upper semicontinuous and either $\gph\overline{G} \subseteq \gph T$ or $T$ has closed values, then $T$ is submap approximable; 
    in addition, if  either $\gph\overline{\conv}G \subseteq \gph T$ or $T$ has also convex values, then $T$ is $\conv$-submap approximable.
    
    \item If $G$ is h-upper semicontinuous with convex values and either $\gph\overline{G} \subseteq \gph T$ or $T$ has closed values, then $T$ is $\conv$-submap approximable.
    
    \item In finite-dimensional spaces, if $G$ is h-upper semicontinuous with compact values and either $\gph \conv G \subseteq \gph T$ or $T$ has convex values, then $T$ is $\conv$-submap approximable.
\end{enumerate}
\end{proposition}

\begin{remark}
   In Proposition \ref{prop1}, our focus was only on how to get conditions $i')$ and/or $i'')$ of Definitions \ref{def1} and \ref{defcosubmap} through the usage of suitable selections in combination with classical arguments of set-valued analysis:
    sufficient conditions to guarantee the existence of such a $G$ will be provided in Subsection \ref{Section2.3}.
    At the same time, it is worthwhile to point out that:
    \begin{itemize}
        \item[-] in 1, 2 and 3 (in contrast to 4) of Proposition \ref{prop1}, $G$ is not necessarily upper semicontinuous;
        \item[-] in 2 and 4 of Proposition \ref{prop1}, in order to get the property i''), it is required either a suitable graphical inclusion or certain conditions on the values of $T$, although it could also be guaranteed differently. 
        This choice was only to simplify in order to avoid other technical and less classical arguments out of the scope of the paper (see, e.g., the concept of regular local convexity \cite{AuPeRiSc25} to get convex-valued selection from set-valued maps without necessarily convex values).
    \end{itemize}
\end{remark}

Following \cite{CeLa69}, the next result provides a key operative tool for the proposed selection approach:
we prove it for the $\conv$-submap approximable case being that, for the submap approximable case, the proof follows simpler lines.

\begin{proposition}\label{Prop2}
Let $T:X \m Y$ be $\conv$-submap approximable, with $G$ its selection and $\{g_\epsilon\}$ $\epsilon$-approximations of $G$.
Then, if there exists a sequence $\epsilon_n \rightarrow0$ such that $(x_{\epsilon_n},y_{\epsilon_n}) \in \gph g_{\epsilon_n}$ and $(x_{\epsilon_n},y_{\epsilon_n}) \rightarrow (x_0,y_0)$, then $(x_0,y_0) \in \gph \conv G \subseteq \gph T$.
\end{proposition}

\Proof
    Since $\sup\{d((x,y),\gph G): (x,y) \in \gph g_{\epsilon_n}\}=d^*(\gph g_{\epsilon_n}, \gph G) \rightarrow 0$, if $(x_{\epsilon_n},y_{\epsilon_n}) \in \gph g_{\epsilon_n}$, then $d((x_{\epsilon_n},y_{\epsilon_n}),\gph G)\rightarrow0$ as $\epsilon_n \rightarrow 0$ from the nonnegativity of the distance function. 
    Moreover, from its continuity and the fact that  $(x_{\epsilon_n},y_{\epsilon_n}) \rightarrow (x_0,y_0)$, it follows that
    $$
    0=\lim_{\epsilon_n \rightarrow 0} d((x_{\epsilon_n},y_{\epsilon_n}),\gph G)=d((x_0,y_0),\gph G),
    $$
 so that, thanks to the closedness of $\conv G$, one can conclude that
 $$
 (x_0,y_0) \in \overline{ \gph G} \subseteq \overline{ \gph \conv G} = \gph \conv G \subseteq \gph T,
 $$
that is, $y_0 \in \conv G(x_0) \subseteq T(x_0)$.
\qed

\begin{remark}\label{Remark3}
    A classical sufficient condition to guarantee the existence of a sequence $\epsilon_n \to 0$ such that  $\gph g_{\epsilon_n} \ni (x_{\epsilon_n}, y_{\epsilon_n}) \to (x_0, y_0)$ consists in requiring:
    \begin{itemize}
            \item[-] for each $\epsilon>0$, $\rg g_\epsilon \subseteq \conv \rg G$ (as in Cellina's works);
        \item[-] the compactness of $\conv \gph G$ (or, of $\conv \gph \conv G$ in the $\conv$-submap approximable case).
    \end{itemize}
In particular, if $X=Y$ is a completely metrizable locally convex space and $G$ (or, $\conv G$) is compact, then we can consider an initial sequence $\tilde{\epsilon}_n \to 0$ where each $(x_{\tilde{\epsilon}_n}, y_{\tilde{\epsilon}_n})$ is given by a fixed-point of the $\tilde{\epsilon}_n$-approximation $g_{\tilde{\epsilon}_n}$. 
Thus, as 
$$
\{x_{\tilde{\epsilon}_n}\} = \{g_{\tilde{\epsilon}_n}(x_{\tilde{\epsilon}_n})\} \subset \conv \rg G$$
and the closure of the latter is compact, there exists a sequence $\epsilon_n \to 0$ (extracted as a subsequence of $\tilde{\epsilon}_n$) such that $$
(x_{\epsilon_n}, y_{\epsilon_n}) = (x_{\epsilon_n}, x_{\epsilon_n}) \to (x_0, x_0) = (x_0, y_0).
$$
In any case, it is worthwhile to notice that we do not necessarily need compactness-like properties on $T$ and/or its graph:
this is an advantage of this approach.
\end{remark}

Aware of this classical argument, we now aim to go further:
by introducing the next property, our target is to provide minimal requirements on the problem in order to enlarge the applicability of the considered classes.
In what follows, $\Delta=\{(x,x): x \in X\}$ denotes the diagonal of the product space $X \times X$.

\begin{definition}\label{diagcomp}
Let $\Gamma:X \m X$ and $\{\gamma_\epsilon\}$ be its $\epsilon$-approximations.
Then, $\Gamma$ is said to be \emph{$\epsilon$-diagonally compact} if there exists a sequence $\epsilon_n \rightarrow 0$ such that $(\gph \gamma_{\epsilon_n} \cap \Delta) \neq \emptyset$ for all $n \in \mathbb{N}$ and
$$
A= \bigcup_{n \in \mathbb{N}} (\gph \gamma_{\epsilon_n} \cap \Delta) \ \ \ \text{has compact closure}.
$$ 
\end{definition}
\begin{remark}
It is worthwhile to notice that
\begin{itemize}
    \item[-] the requirement  $(\gph \gamma_{\epsilon_n} \cap \Delta) \neq \emptyset$ for all $n \in \mathbb{N}$ does not imply that every approximation of the continuous family $\{\gamma_\epsilon\}$ must have a fixed-point: 
    it only ensures the existence of at least one sequence tending to zero along which fixed-points definitively exist.
    In particular, if the intersection is nonempty for $n \geq \bar{n}$, one can simply drop the first $\bar{n}-1$ terms and re-index the sequence;
    \item[-] in general, $A$ need not be closed as a union of infinitely many closed sets.
Additionally, in general, $\overline{A}$ is not necessarily compact:
for instance, in the trivial case of 
\begin{center}
$X=\mathbb{R}$, $\Gamma(x)=x$ and $\gamma_{\epsilon}(x)=x$ for any $\epsilon >0$.
\end{center}
For any chosen sequence $\epsilon_n \rightarrow 0$, one has $\overline{A}=\Delta$, which is not compact.
\end{itemize}
\end{remark}

Thus, in the context of Definitions \ref{def1} and \ref{defcosubmap},  if $G$ is $\epsilon$-diagonally compact, then both $T$ and $G$ (or $\conv G$) are not necessarily compact, as in the following example.

\begin{example}\label{Exmple2}
Let $X=\ell_2$ be the Hilbert space of the 2-summable sequences of real numbers, $u \in X$ with $\|u\|=1$, and $G(=T): \overline{B} \m \overline{B}$ defined as
$$
G(x)=\left\{y \in \overline{B}: \|y\| \leq \frac{1}{2} \|x\|\right\};
$$
clearly, $G$ is not ($\|\cdot\|$-)compact.
However, if we consider $\{g_{\epsilon_n}\}$ with each $g_{\epsilon_n}$ defined as
$$
g_{\epsilon_n}(x)=\frac{1}{2}x + \frac{1}{2n}u\ \  \implies\ \ d^*(\gph g_{\epsilon_n}, \gph G) \rightarrow 0 \ \ \text{ as }\ \ n \rightarrow\infty
$$
and, as $\fix g_{\epsilon_n} =\left\{x_{\epsilon_n}  \in X: x_{\epsilon_n}=\frac{1}{n}u \right\}$ and $\frac{1}{n} \rightarrow0$ as $n\rightarrow \infty$, then $\overline{A}=\left\{(\frac{1}{n}u,\frac{1}{n}u): n \in \mathbb{N}\right\} \cup \{(0,0)\}$ is compact.
\end{example}

It is worthwhile to notice that, if $T$ is submap approximable (or, $\conv$-submap approximable), with $G$ its selection and $\epsilon$-diagonally compact, the fact that $G$ (or, $\conv G$) has a closed graph does not necessarily imply that it is upper semicontinuous with compact values.
In addition, to further support the proposed property, it is now important to provide some sufficient conditions.
Preliminarily, we recall that if we consider the projection map $\pi: \Delta \rightarrow X$ defined as $\pi(x,x)=x$, it is a homeomorphism;
in particular, we denote $\pi(\overline{A})=\overline{A}_X$.
Thus, $\overline{A}$ is compact if and only if $\overline{A}_X$ is, and $A$ is bounded if and only if $A_X$ is.

\begin{proposition}\label{Prop3}
    Let $T:X \m X$ be submap (or $\conv$-submap) approximable, with $G$ its selection and $\{g_\epsilon\}$ $\epsilon$-approximations of $G$. 
    If there exists a sequence $\epsilon_n \rightarrow0$ such that $(\gph g_{\epsilon_n} \cap \Delta) \neq \emptyset$ for all $n \in \mathbb{N}$, then $G$ is $\epsilon$-diagonally compact if one of the following holds.
    \begin{enumerate}
        \item $G$ (or $\conv G$) is compact and each $\rg g_{\epsilon_n} \subseteq \overline{\rg G}$ (or $\rg g_{\epsilon_n} \subseteq  \overline{\rg \conv G}$).
        \item $X$ is Banach space, $G$ (or $\conv G$) is $\alpha$-condensing, $A$ bounded and $\alpha(\fix g_{\epsilon_n})=0$ for all $n \in \mathbb{N}$.
    \end{enumerate}
\end{proposition}

\Proof
$\ $\\
1. The claim follows as 
$$
A \subseteq \bigcup_{\epsilon_n} \rg g_{\epsilon_n} \times\bigcup_{\epsilon_n} \rg g_{\epsilon_n} \implies \overline{A} \subseteq \overline{\rg G} \times \overline{\rg G}
$$
since the Cartesian product of compact sets is compact and $\overline{A}$ is a closed subset of $ \overline{\rg G} \times \overline{\rg G}$.\\
2. First, we suppose that $\overline{A}_X$ is not compact, that is, $\alpha(A_X)>0$.
Thus, there exists a sequence, taking a subsequence if necessary, $\{x_{\epsilon_n}\} \subseteq A_X$ such that $\alpha(\{x_{\epsilon_n}\}) >0$ as $\epsilon_n \rightarrow 0$:
in particular, this is guaranteed by the fact that $\alpha(\fix g_{\epsilon_n})=0$ for all $n \in \mathbb{N}$.
Since $d^*(\gph g_{\epsilon_n}, \gph G) < \epsilon_n$  with $\epsilon_n \rightarrow0$, for each element $x_{\epsilon_n}=g_{\epsilon_n}(x_{\epsilon_n})$ of such the sequence there exist 
$$
(z_{\epsilon_n},v_{\epsilon_n}) \in \gph G \ \ \ \text{such that}\ \ \ \|x_{\epsilon_n}- z_{\epsilon_n}\| < \epsilon_n \ \text{ and }\  \|x_{\epsilon_n}- v_{\epsilon_n}\| < \epsilon_n;
$$
by considering $\{ z_{\epsilon_n}\}$ and $\{v_{\epsilon_n}\}$, we now prove both their boundedness and 
\begin{equation}\label{equalityProp3}
\alpha(\{x_{\epsilon_n}\})=\alpha(\{z_{\epsilon_n}\})=\alpha(\{v_{\epsilon_n}\}).
\end{equation}
We start by verifying the boundedness of $\{z_{\epsilon_n}\}$ (same arguments for $\{v_{\epsilon_n}\}$).
Since $A_X$ is bounded, there exists $M>0$ such that $\|x_{\epsilon_n}\| \leq M$ for each $n$, and since $\epsilon_n \rightarrow 0$, there exists $K >0$ such that $\epsilon_n \leq K$ for all $n$:
so, it follows that 
$$
\|z_{\epsilon_n}\| \leq \|z_{\epsilon_n}-x_{\epsilon_n} \| + \|x_{\epsilon_n}\| \leq \epsilon_n + M \leq K+M.
$$
Now, we prove that $\alpha(\{x_{\epsilon_n}\})=\alpha({\{z_{\epsilon_n}\}})$ (same arguments for $\{v_{\epsilon_n}\}$). 
For any fixed $\bar{\epsilon} >0$, as $\epsilon_n \rightarrow 0$, there exists $N \in \mathbb{N}$ such that $\epsilon_{n} < \bar{\epsilon}$ for all $n > N$:
in this way, one has $\|x_{\epsilon_{n}}-z_{\epsilon_{n}}\| < \bar{\epsilon}$ for all $n > N$ so that
$$
\{x_{\epsilon_{n}}\}_{n > N} \subseteq (\{z_{\epsilon_{n}}\}_{n > N} + \bar{\epsilon}B) \ \ \ \text{ and } \ \ \ \{z_{\epsilon_{n}}\}_{n > N} \subseteq (\{x_{\epsilon_{n}}\}_{n > N} + \bar{\epsilon}B).
$$
From the previous inclusions and the properties of $\alpha$, it follows that
$$
\alpha (\{x_{\epsilon_{n}}\}_{n > N}) \leq \alpha (\{z_{\epsilon_{n}}\}_{n > N} + \bar{\epsilon}B) \leq \alpha(\{z_{\epsilon_{n}}\}_{n > N})+ \bar{\epsilon}\alpha(B)$$
and
$$
\alpha (\{z_{\epsilon_{n}}\}_{n > N}) \leq \alpha (\{x_{\epsilon_{n}}\}_{n > N} + \bar{\epsilon}B) \leq \alpha(\{x_{\epsilon_{n}}\}_{n > N})+ \bar{\epsilon}\alpha(B);
$$
again, since $\bar{\epsilon}>0$ is arbitrary, then $\bar{\epsilon}\alpha(B) \rightarrow0$ as $\bar{\epsilon} \rightarrow 0$ and the claimed equality follows.

At this point, since $G$ is $\alpha$-condensing with nonempty closed values and $\{z_{\epsilon_{n}}\}$ is bounded, with $\alpha(\{z_{\epsilon_n}\})=\alpha(\{x_{\epsilon_n}\})>0$, it results $\alpha(G(\{z_{\epsilon_{n}}\})) < \alpha(\{z_{\epsilon_{n}}\})$.
Thus, from the properties of $\alpha$, (\ref{equalityProp3}) and the fact that $\{v_{\epsilon_{n}}\} \subseteq G(\{z_{\epsilon_{n}}\})$, it follows that
$$
\alpha(\{v_{\epsilon_{n}}\}) \leq \alpha (G(\{z_{\epsilon_{n}}\})) < \alpha (\{z_{\epsilon_{n}}\}) \ \ \ \implies \ \ \  \alpha(\{z_{\epsilon_{n}}\}) \leq \alpha (G(\{z_{\epsilon_{n}}\})) < \alpha (\{z_{\epsilon_{n}}\}),
$$
which is a contradiction, concluding the proof.
\qed

Notice that, in general, the converse implication of point 2 in Proposition \ref{Prop3} does not hold.

\begin{example}
Let $X=\ell_2$ be a Hilbert space and $G(=T): \overline{B} \m \overline{B}$ defined as
$$
G(x)=\left\{y \in \overline{B}: \|y -\frac{1}{2}x\| \leq \frac{1}{2}\right\}.
$$
Notice that $G(\overline{B})=\overline{B}$:
indeed, $G(\overline{B}) \subseteq\overline{B}$ since $y \in G(x)$ is such that $\|y\| \leq \|y-\frac{1}{2}x\|+\|\frac{1}{2}x\| \leq 1$ for any $(x,y) \in \gph G$;
additionally, $\overline{B} \subseteq G(\overline{B})$ since for any $z \in \overline{B}$ one always has $z \in G(z)$ as $\fix G=\overline{B}$.
Thus, as $\alpha(\overline{B})=1$, $G$ is not $\alpha$-condensing. 
However, if we consider $\{g_{\epsilon_n}\}$ with each $g_{\epsilon_n}$ defined as in Example \ref{Exmple2} so that $\alpha(\fix g_{\epsilon_n})=0$ for all $n \in \mathbb{N}$, then  $\overline{A}=\left\{(\frac{1}{n}u,\frac{1}{n}u): n \in \mathbb{N}\right\} \cup \{(0,0)\}$ is compact.
\end{example}

In addition, we now provide some sufficient conditions for the requirements made on $A$ in Proposition \ref{Prop3}.

\begin{lemma}\label{SufCondAbound}
    Let $X$ be a normed space and $T:X \m X$ submap (or, $\conv$-submap) approximable, with $G$ its selection and $\{g_\epsilon\}$ $\epsilon$-approximations of $G$.
    If there exist $\lambda \in [0,1)$ and $c>0$ such that $\sup_{y \in G(x)}\|y\| \leq \lambda \|x\| +c$ for all $x \in X$, then the following statements hold.
    \begin{enumerate}
        \item $A$ is bounded.
        \item In addition, if $X$ is finite-dimensional or $X$ is Banach with each $g_\epsilon$ compact or $\alpha$-condensing, then $A \neq \emptyset$ and $\alpha(\fix g_{\epsilon_n})=0$ for all $n \in \mathbb{N}$.
    \end{enumerate}
\end{lemma}

\Proof $\ $\\
1. Let $(x_{\epsilon_n}, x_{\epsilon_n}) \in \gph g_{\epsilon_n}$, with $\epsilon_n \rightarrow 0$.
Since $d^*(\gph g_{\epsilon_n}, \gph G) < \epsilon_n$, there exists $(z_{\epsilon_n},v_{\epsilon_n}) \in \gph G$ such that $\|x_{\epsilon_n}-z_{\epsilon_n}\| < \epsilon_n$ and $\|x_{\epsilon_n}-v_{\epsilon_n}\|< \epsilon_n$.
In this way, since 
$$
\|z_{\epsilon_n}\| \leq \|z_{\epsilon_n}-x_{\epsilon_n}\|+\|x_{\epsilon_n}\|< \epsilon_n + \|x_{\epsilon_n}\|, 
$$
one has
$$
\|x_{\epsilon_n}\| \leq \|x_{\epsilon_n}-v_{\epsilon_n}\|+\|v_{\epsilon_n}\| < \epsilon_n+ \lambda \|z_{\epsilon_n}\|+c<  \epsilon_n+ \lambda(\epsilon_n + \|x_{\epsilon_n}\|) +c 
$$
so that, as $\lambda \in [0,1)$, it follows that
\begin{equation}\label{bound}
    \|x_{\epsilon_n}\| < \frac{(1+\lambda)\epsilon_n + c}{1-\lambda}.
\end{equation}
Thus, also when $\epsilon_n\rightarrow 0$, the boundedness of the sequence is preserved.\\
2. Let $\epsilon>0$ and $r_\epsilon= \frac{(1+\lambda)\epsilon + c}{1-\lambda}$. 
If we consider $x_\epsilon \in r_\epsilon\overline{B}$ and $(z_{\epsilon},v_{\epsilon}) \in \gph G$ such that $\|x_{\epsilon}-z_{\epsilon}\| < \epsilon$ and $\|g_\epsilon(x_{\epsilon})-v_{\epsilon}\|< \epsilon$, then
\begin{equation*}
    \begin{split}
   \|g_\epsilon(x_{\epsilon})\| \leq \|g_\epsilon(x_{\epsilon})-v_{\epsilon}\|+\|v_{\epsilon}\|< \epsilon + \lambda\|z_{\epsilon}\|+c&< \epsilon + \lambda(\epsilon+\|x_{\epsilon}\|)+c\\
   &\leq \epsilon + \lambda(\epsilon+r_{\epsilon})+c=r_\epsilon,
    \end{split}
\end{equation*}
that is, $g_\epsilon(r_\epsilon\overline{B}) \subseteq r_\epsilon\overline{B}$.
In this way, if we consider
$$
\tilde{g}_\epsilon:r_\epsilon\overline{B} \rightarrow r_\epsilon\overline{B}\ \ \text{ defined as }\ \ \tilde{g}_\epsilon(x)=g_\epsilon(x)\ \ \forall x \in r_\epsilon\overline{B},
$$
then $(x_{\epsilon}, x_{\epsilon}) \in \gph g_{\epsilon}$ if $X$ is finite-dimensional due to Brouwer's fixed point theorem.
Instead, in the other cases, the statement follows by using Schauder's and Sadovskii's fixed point results, respectively.
Thus, as $\fix g_\epsilon$ is closed (by the continuity of $g_\epsilon$) and bounded (as subset of $A_X$), $\alpha (\fix g_\epsilon)=0$ follows trivially if $X$ is finite-dimensional or $g_\epsilon$ is compact;
instead, when $g_\epsilon$ is $\alpha$-condensing and $X$ Banach space, if we assume $\alpha (\fix g_\epsilon)>0$ then it follows that
$$
\alpha(\fix g_\epsilon)=\alpha(g_\epsilon(\fix g_\epsilon))<\alpha(\fix g_\epsilon),
$$
which is a contradiction.
\qed

It is worthwhile to notice that in point  2
of Lemma \ref{SufCondAbound}, the compactness of each $ g_\epsilon$ appears as a possible assumption if $X$ is infinite-dimensional:
however, if the requirements of point 1 in Proposition \ref{Prop3} hold, then it follows as a natural consequence.


\subsection{Relationship with other classes}\label{Section2.3}

At this point, it is worthwhile to go deeper (in addition to the first analysis of Proposition \ref{prop1}) into the conditions we require in order to relate them to the existing literature.
Indeed, as the property of $\epsilon$-diagonally compactness has already been analyzed in this sense, our focus will now be on the properties characterizing Definitions \ref{def1} and \ref{defcosubmap}.

Let $G,T: X \m Y$, with $\gph  G \subseteq \gph T$, the condition $ii')$ involved in the definition of the submap (or, $\conv$-submap) approximable property requires
\begin{center}
    \emph{for each $\epsilon >0$, there exists an $\epsilon$-approximation $g_\epsilon$ of $G$},
\end{center}
which clearly collapses in condition $ii)$ of the approximable set-valued maps proposed by G\'orniewicz and Lassonde whenever $\gph  G = \gph T$. 
In this setting, there is a huge literature (see, e.g., \cite{AuCe84, FiPe75, HuPa97}) starting from Cellina's pioneering works \cite{Ce69, CeLa69} that guarantees the required condition:
in particular, apart from the classical conditions of convexity and closedness/compactness of the values (or suitable refinements), the common requirement is the upper semicontinuity of the considered $T$ or an its weakened version (called, weakly $h^*$-upper semicontinuity) in \cite{DeMy86}.

Instead,  the condition $i')$ involved in the definition of the submap approximable property requires
\begin{center}
    \emph{$G$ is a closed graph submap of $T$},
\end{center}
which clearly collapses in condition $i)$ of the approximable set-valued maps proposed by G\'orniewicz and Lassonde whenever $\gph  G = \gph T$ and it is upper semicontinuous with compact values.
However, for condition $i')$ (and $i'')$) that represents the effective generalization from the class studied in \cite{GoLa94}, now it is important to emphasize its \emph{submap nature} and, so, provide sufficient conditions to get it:
to this aim, it is important to have in mind the following example.
\begin{example}\label{Example4}
    Let $X=\:]-\infty,1]$, $Y=\mathbb{R}$ and
    
\begin{equation*}
   T(x)= \begin{cases}
        \left\{\frac{1}{1-x}-2\right\} \cup \Bigl[\frac{1}{1-x}, \frac{1}{1-x} +1\Bigr[\ \ \: \text{ if } x<1\\
        [2,3] \cup \{4\} \ \ \ \  \ \ \ \ \ \ \ \ \ \ \ \ \ \ \ \ \ \ \ \  \text{ if } x=1\end{cases};
\end{equation*}
clearly, $T$ is not upper semicontinuous at $x=1$ and it is without convex closed values. 
However, if one considers $G:X\m Y$ defined as
\begin{equation*}
   G(x)= \begin{cases}
        \left\{\frac{1}{1-x}-2\right\}\ \ \: \text{ if } x<1\\
        [2,3] \ \ \ \ \ \ \ \  \ \ \ \text{ if } x=1\end{cases},
\end{equation*}
then it is a closed submap of $T$ (although it is still not upper semicontinuous).
In particular, let $(x_n,y_n) \in \gph G$ such that $(x_n,y_n) \rightarrow (\bar{x},\bar{y}) \in X \times Y$:
if $\bar{x} <1$, then the closedness follows from the continuity of $x \rightarrow \frac{1}{1-x}-2$;
instead, if $\bar{x}=1$, for $n$ sufficiently large (as $x_n<1$ is not possible as otherwise $y_n \rightarrow \infty$) $x_n=1$ eventually yield $y_n \in [2,3]$ so that $(x_n,y_n) \rightarrow (1,\bar{y}) \in \gph G$. 
In addition, notice that:
\begin{itemize}
    \item[-] it is not possible to find any upper semicontinuous submap of $T$ due to its pathological behavior approaching $x=1$;
    \item[-] for each $\epsilon >0$, let $\delta \in (0,\epsilon)$, we can consider $g_\epsilon: X \rightarrow Y$ defined as
 \begin{equation*}
   g_\epsilon(x)= \begin{cases}
        \left\{\frac{1}{1-x}-2\right\}\ \ \: \text{ if } x \leq 1 - \delta\\
        \{\frac{1}{\delta}-2\} \ \ \ \  \ \ \ \text{ if } 1- \delta <x\leq 1\end{cases},
\end{equation*}   
so that  $d^*(\gph g_\epsilon, \gph G)<\epsilon$ (that is, also condition $ii')$ of Definition \ref{def1} is met).
In particular, since $\gph g_\epsilon=\gph G$ for $x \in \:]-\infty, 1-\delta]$, the relevant part of the verification relies when $x \in \:]1-\delta, 1]$ since, by selecting $(x, \frac{1}{\delta}-2) \in \gph g_\epsilon$ and $(1-\delta, \frac{1}{\delta}-2) \in \gph G$, we get that the value of $d^*$ is at most $\delta (< \epsilon)$;
    \item[-] neither $T$ nor $G$ is compact or $\alpha$-condensing, being that they map bounded sets (for instance, $[0,1]$) into unbounded subsets of $Y$ due to its pathological behavior approaching $x=1$.
    However, $G$ is $\epsilon$-diagonally compact   if we take $\epsilon_n < \frac{1}{3}$. 
\end{itemize}
\end{example}

Now, the natural question that arises is how to guarantee the existence of such a selection.
A first answer comes directly from classical set-valued analysis theory: 
one can obtain the closed submap $G$ (or $\conv G$) as the intersection of a family of closed set-valued maps (with convex values). 
For instance, a similar technique is used in Example \ref{NormalOp}.
Instead, inspired by Example \ref{Example4}, we can provide the following result.
\begin{proposition}\label{newsufcond}
Let $T:X \m Y$ be a set-valued map, $U \subseteq X$ be an open set, $Q=X \setminus U$ and 
\begin{enumerate}
    \item there exists $G_U:U \m Y$ closed such that $G_U(x) \subseteq T(x)$ for all $x \in U$,
    \item there exists $G_Q:Q \m Y$ closed such that $G_Q(x) \subseteq T(x)$ for all $x \in Q$,
    \item for any sequence $\{x_n\} \subset U$ converging to $\bar{x} \in Q$, if there exists a sequence $y_n \in G_U(x_n)$ converging to some $\bar{y} \in Y$, then $\bar{y} \in G_{Q}(\bar{x})$.
\end{enumerate}
Then, the set-valued map $G:X \m Y$ defined as
\begin{equation*}
    G(x)=\begin{cases}
        G_U(x)\ \ \ \text{ if } x\in U,\\
        G_Q(x)\ \ \ \text{ if } x\in Q,\\
    \end{cases}
\end{equation*}
is a closed submap of $T$.
\end{proposition}

\Proof
For any $(x_n,y_n) \in \gph G$ such that $(x_n,y_n) \rightarrow (\bar{x},\bar{y}) \in X \times Y$, we have to prove that $\bar{y} \in G(\bar{x})$.
Thus, we distinguish two cases: 
$\bar{x} \in U$ and, subsequently, $\bar{x} \in Q$.
In the first case, as $U$ is open, there exists $N \in \mathbb{N}$ such that $x_n \in U$ for all $n > N$:
in this way, as $y_n \in G_U(x_n)$  for all $n > N$, then $\bar{y} \in G(\bar{x})$ follows thanks to the closedness of $G_U$.
Instead, in the second case, since every element of $\{x_n\}$ belongs to either $U$ or $Q$, we consider the following index sets
$$
I_U=\{n \in \mathbb{N}: x_n \in U\}\ \text{ and }\ I_Q=\{n \in \mathbb{N}: x_n \in Q\}\ \text{ such that } \ I_U \cup I_Q=\mathbb{N}.
$$
If $|I_U|< \infty$ and $|I_Q|=\infty$, then the sequence is definitively in $Q$:
in this way, taking a subsequence $\{(x_{n_k},y_{n_k})\}$ entirely contained in $Q \times Y$, since $y_{n_k} \in G_Q(x_{n_k})$  for all $k$, $(x_n,y_n) \rightarrow (\bar{x},\bar{y})$ and $G_Q$ is closed, then $\bar{y} \in G(\bar{x})$.
If $|I_U|= \infty$ and $|I_Q|<\infty$, then the sequence is definitively in $U$:
in this way, taking a subsequence $\{(x_{n_j},y_{n_j})\}$ entirely contained in $U \times Y$, since $\{x_{n_j}\} \subset U$ converges to $\bar{x} \in Q$, with $y_{n_j} \in G_U(x_{n_j})$  converging to $\bar{y} \in Y$, then $\bar{y} \in G(\bar{x})$ according to assumption 3.
Finally, if $|I_U|= \infty$ and $|I_Q|=\infty$, we can extract simultaneously  $\{(x_{n_j},y_{n_j})\} \subset \gph G_U$ and $\{(x_{n_k},y_{n_k})\} \subset \gph G_Q$:
in particular, as $(x_n,y_n) \rightarrow (\bar{x},\bar{y})$, both independently converge to $(\bar{x},\bar{y})$.
In this way, the closedness of $G_Q$ leads to $\bar{y} \in G(\bar{x})$;
while, as $x_{n_j} \rightarrow \bar{x} \in Q$ with $y_{n_j} \rightarrow \bar{y} \in Y$, then the thesis follows according to assumption 3.
\qed

\begin{remark}
    If we focus on requirement 3 of Proposition \ref{newsufcond}, we point out that it provides a flexible tool to handle certain pathological behaviors:
    for instance, if every choice $y_n \in G_U(x_n)$ satisfies $\|y_n\| \rightarrow \infty$ whenever $x_n \in U$ approaches to $\bar{x} \in Q$, then requirement 3 is vacuously true.
    In particular, this last case captures the behavior of Example \ref{Example4}:
    if we pose $U=\:]-\infty,1[$ and $Q=\{1\}$, then for any sequence $x_n \rightarrow 1^-$ one has $y_n \rightarrow + \infty$, that is, requirement 3 is vacuously true ensuring the closedness of $G$ (despite the lack of upper semicontinuity).    
\end{remark}

Additionally, we now aim to get our property by using others available in the literature.
To this goal, we firstly need to recall the \emph{Generalized Transfer Open Lower Section} (GTOLS) property introduced in \cite{Sc15}:
\begin{center}
     $T$ is GTOLS at $x \in X$ if $T(x) \neq \emptyset$ implies that there exist an $U_{x}\in \N(x)$ and an upper semicontinuous submap $G_{x}: U_{x} \m Y$ with nonempty compact convex values.
\end{center}
This continuous-like property is of great relevance for two main facts:
\begin{itemize}
    \item[-] under suitable assumptions \cite[Theorem 1]{Sc15}, it provides a full characterization for the existence of a selection upper semicontinuous with nonempty compact convex values;
    \item[-]  it strictly includes important classes of maps (for instance, set-valued maps with open fibers and the local intersection property).
\end{itemize}
From this paper, other refinements were developed in the literature by using similar techniques:
 for technical reasons linked to the partition of the unity, a common requirement is the convexity of the values of $T$.
Instead, from another point of view but always starting from local properties, \cite{AuPeRiSc25} provides a different approach to the existence of selections starting from set-valued maps without necessarily convex values. 
These facts lead to the next result.

\begin{proposition}\label{SufCond1}
Let $X$ be a metric space, $Z$ be a metric locally convex space and $T: X \m Y$, with $Y \subseteq Z$ nonempty compact convex. 
Then, it is submap  (or $\conv$-submap)  approximable if one of the following statements holds.
    \begin{enumerate}
        \item  $T$ is GTOLS with nonempty convex values.
        \item $T$ is lower semicontinuous, regular locally convex with closed values.
    \end{enumerate}
\end{proposition}

\Proof
Since $X$ is metric, it is also paracompact.
Hence, there exists an upper semicontinuous submap $G$ of $T$ with nonempty compact convex values thanks to \cite[Theorem 1]{Sc22}.
Clearly, as $Y$ is compact, it is also totally bounded:
thus, also $\rg G \subseteq Y$ preserves this property.
In this way, statement 1 follows thanks to \cite[Theorem 1]{Ce69} applied to $G$.
For statement 2, the arguments are the same once the desired submap $G$ is obtained, in this case, by using \cite[Theorem 4.2]{AuPeRiSc25}.
\qed

In general, the converse of Proposition \ref{SufCond1} does not hold.
Again, going deeper in the literature, it is important to consider the very general class introduced in \cite{La91}.
To this aim, we preliminarily recall $D$ is $\sigma$-compact if it can be expressed as the union of at most countably many compact
spaces (for instance, a compact space is $\sigma$-compact and a regular $\sigma$-compact space is paracompact).
Thus, the quoted class is defined as 
\begin{equation*}
\begin{split}
 \mathcal{K}^+_c(X,Y)=\{T: X \m Y:\ \forall D \subset X\ \sigma\text{-compact } \ \exists&\: \widetilde{G} \in \mathcal{K}_c(D,Y)\ \text{ such that }\\
 &\: \widetilde{G}(x) \subset T(x) \ \ \forall x \in D\},
 \end{split}
\end{equation*}
where $\mathcal{K}_c(D,Y)$ denotes the class of Kakutani factorizable maps \cite{La90} for each $D\subseteq X$ $\sigma\text{-compact }$, that is, set-valued maps defined as 
$$
\widetilde{G}=\widetilde{G}_n \circ \widetilde{G}_{n-1}\circ \cdots \circ \widetilde{G}_1 \ \ \text{so that}\ \widetilde{G}: D=X_{1} \stackrel{\widetilde{G}_{1}}{\m} X_{2}  \stackrel{\widetilde{G}_{2}}{\m} \cdots \stackrel{\widetilde{G}_{n-1}}{\m} X_{n}\stackrel{\widetilde{G}_{n}}{\m} X_{n+1}=Y
$$
with each factor submap $\widetilde{G}_i$ being upper semicontinuous with nonempty compact convex values and each factor space $X_2,\dots,X_{n+1}$ being a convex set in a topological vector space.
Clearly, if the selection $\widetilde{G}: D \m Y$ is upper semicontinuous with nonempty compact convex values, then $\widetilde{G} \in \mathcal{K}_c(D,Y)$;
the converse, in general, does not hold.
Notice that \cite[Proposition 2]{La91} provides some important classes of set-valued maps that are included in  $ \mathcal{K}^+_c(X,Y)$.

Anyway, the question is the detection of the assumptions on each factor map $\widetilde{G}_i$ needed to guarantee $\widetilde{G}$ is approximable in the sense of G\'orniewicz-Lassonde (and thus, as a selection of $T$, also submap or $\conv$-submap approximable):
an important answer in this direction is given in \cite[Theorem 2.5]{GoLa94} by requiring, in our framework, the compactness of $D$ and the approximability of each $\widetilde{
G}_i$.

\begin{proposition}\label{SufCond2}
Let $W$ be a metric space, $Z$ be a metric locally convex space and $T: X \m Y$, with $X \subseteq W$ compact and $Y \subseteq Z$ convex and complete. 
If $T \in \mathcal{K}^+_c(X,Y)$ and, for $D=X$,  $\widetilde G\in \K_c(X,Y)$ can be chosen to admit a factorization with $X_2,\ldots,X_n$ complete convex subsets of metrizable locally convex spaces, then $T$ is submap approximable.
In addition, if $T$ has closed convex values, then it is also $\conv$-submap  approximable.
\end{proposition}

\Proof
Firstly, as $T \in \mathcal{K}^+_c(X,Y)$ and $X$ is $\sigma$-compact being compact, there exists $\widetilde{G} \in \mathcal{K}_c(X,Y)$, that is, $\widetilde{G}=\widetilde{G}_n \circ \widetilde{G}_{n-1}\circ \cdots \circ \widetilde{G}_1$ with $\gph \widetilde{G} \subseteq \gph T$.
For each $i=1,\dots,n$, since $X$ is compact and each $\widetilde{G}_{i}$ is upper semicontinuous with nonempty compact (convex) values, it follows that the closed convex hull of $\rg \widetilde{G}_i$ restricted to the compact set (representing the relevant domain)
$$
\widetilde{G}_{i-1} \circ \cdots \circ \widetilde{G}_1(X)
$$
is compact, hence totally bounded.
In this way, for each $i=1,\dots,n$, it follows that $\widetilde{G}_{i}$ also has the property $ii')$ of the definition of submap approximable thanks to \cite[Theorem 1]{Ce69}.
In this way, $\widetilde{G}$ is approximable thanks to \cite[Theorem 2.5]{GoLa94}, that is, $T$ is submap approximable. 
In addition, although $\widetilde{G}$ has not necessarily convex values, if $T$ has closed convex values, then it is co-submap approximable being that $\gph \overline{\conv} \widetilde{G} \subseteq \gph T$.  
\qed

To conclude this analysis,  it is worthwhile to underline that for all the classes of set-valued maps quoted in Propositions \ref{SufCond1} and \ref{SufCond2}, different fixed point results are proved in \cite{AuPeRiSc25, La91, Sc15}:
all of them provide extensions for the classical(and related refinements) Kakutani's and Himmelberg's theorems (see, e.g., \cite{FiPe75, GoLa94, Hi72, La90}) due to the selection arguments involved.
Thus, in light of the previous considerations/results, we finish the section by going further in a metric framework:
indeed, the next result follows from Proposition \ref{Prop2} as a consequence.

\begin{theorem}\label{Cor1}
Let $T:X \m X$ submap approximable, with $G$ its selection and $\{g_\epsilon\}$ $\epsilon$-approximations of $G$.
If $G$ is $\epsilon$-diagonally compact, then $\fix T \neq \emptyset$.
\end{theorem}

\begin{remark}
Although Theorem \ref{Cor1} holds in a metric framework (instead, some of the quoted fixed point results in less structured spaces), notice that
\begin{itemize}
    \item[-] it does not necessarily require that $T:X \m X$ (or an its selection) is upper/lower semicontinuous with nonempty compact convex values;
    \item[-] it does not necessarily require assumptions of compactness of $X$, compactness of $T$ and/or $G$ (or, more generally, the existence of a compact set including the range space) and condensing requirements.
\end{itemize}
Thus, as is also clear from Example \ref{Example4}, the key is the combination of the submap approximable property with the $\epsilon$-diagonally compactness.
\end{remark}


\section{Towards the applications}\label{Section3}
A natural question that could arise is about the gain of dealing with a selection approach beyond what has already been remarked.
Although its importance in variational analysis and equilibrium theory is well-known (see, e.g., \cite{AuGiMiSc25, Sc22}), now we want to focus on another point of view: 
\begin{center}
    what about its usage in topological degree theory and related applications?
\end{center}
In a finite-dimensional setting, the topological degree theory has its origin with Brouwer in 1912 for continuous single-valued maps; 
in 1934, it was extended by Leray-Schauder to work in infinite dimensions for maps that are compact perturbations of the identity (that is, let $I$ the identity map, they are of the form $I-g$ with $g$ compact function).
In a set-valued framework, the pioneering approaches are due to Granas (via techniques from algebraic topology) and Cellina-Lasota (via a pure analytic approach).
In the sequel, we follow the approach of Cellina-Lasota based on continuous finite-dimensional approximations of suitable perturbations of the identity.
Nevertheless, it is also important to quote Nussbaum's results that extended the Leray-Schauder theory to maps that are of the form of condensing perturbation of the identity;
see \cite{HuPa97} and the references therein for further details.


\subsection{Topological Degree: a different domain}
Let $X$ be a normed space, $\Omega \subseteq X$ be open bounded and $T: \overline{\Omega} \m X$, the degree $D$ is an integer-valued function defined on triples $(I-T, \Omega, p)$ such that  $D(I-T, \Omega, p)$ is, roughly speaking, an algebraic count,  \emph{topologically invariant}, of the number of solutions $x \in \Omega$ of $p \in (x -T(x))$: 
its definition is based on two pillars, that is, suitable requirements on $T$ and the structural Leray-Schauder-type property 
\begin{equation}\label{LScond}
    p \notin (I-T)(bd\: \Omega).
\end{equation}
However, also considering $T$ with the best property in terms of continuity and values, if (\ref{LScond}) is not met, $D$ is not defined:
to overcome this fact, a selection approach could provide a relevant handle, as in the following example.

\begin{example}
Let $\Omega=]-1,1[$, $T:\overline{\Omega} \m \mathbb{R}$ defined as $T(x)=[-1,1]$, and $p=0$.
Although $T$ is continuous with nonempty compact convex values, $D(I-T,]-1,1[, 0)$ is not defined as 
$$bd\:\Omega=\{-1,1\} \subset T(bd\:\Omega)$$ that is, $0 \in (I-T)(bd\: \Omega)$;
however, if we select $G:\overline{\Omega} \m \mathbb{R}$ defined as $G(x)=\Bigl[-\frac{1}{2},\frac{1}{2}\Bigr]$, then (\ref{LScond}) is now verified and $D_{CL}(I-G,]-1,1[, 0)=1$, where $D_{CL}$ denotes the Cellina-Lasota degree.
\end{example}

Motivated by this fact, we move toward the definition of a degree function $D_s$ \emph{under a different domain $M$} but always in the spirit of Cellina-Lasota.
Preliminarily, recall that if we consider $\gamma: \overline{\Omega} \rightarrow X$ continuous, $Y \subseteq X$ a finite-dimensional subspace containing $\rg \gamma$ and $p \in Y \setminus (I-\gamma)(bd\:\Omega)$, then following the approach of Cellina-Lasota (which uses the finite-dimensional reduction property of the Brouwer degree $D_B$) one has
\begin{equation}\label{DefBdeg}
    D(I-\gamma, \Omega, p):= D_B((I-\gamma)_{\restriction_Y}, \Omega \cap Y, p),
\end{equation}
which represents an integer that is independent of the choice of $Y$;
if $\gamma$ is compact,  (\ref{DefBdeg}) coincides also with the Leray-Schauder degree $D_{LS}$.
We say that a sequence $\{\gamma_{\epsilon_n}\}$, with each $\gamma_{\epsilon_n}: \overline{\Omega} \rightarrow X$, is \emph{compact along convergent sequences on $bd\:\Omega$} if, for any sequence $x_n \rightarrow x_0$ in $bd\:\Omega$, the sequence $\{\gamma_{\epsilon_n}(x_n)\}$ admits a convergent subsequence.
On this basis, we formalize the setting of our approach.
\\

\noindent \emph{Our framework}\\
Let $\Gamma: [0,1] \times \overline{\Omega} \m X$ be closed set-valued map and $p:[0,1] \rightarrow X$ continuous.
Consider 
     families $\{\gamma_\epsilon\}$ of continuous maps $\gamma_\epsilon: [0,1] \times \overline{\Omega} \rightarrow X$ such that, for each $\epsilon >0$, $\rg \gamma_\epsilon \:\cup p([0,1])$ is contained in a finite-dimensional subspace $Y_\epsilon \subseteq X$ and  $\gamma_\epsilon(\tau, \cdot)$ is an $\epsilon$-approximation of $\Gamma(\tau, \cdot)$  for every $\tau \in [0,1]$.
     We assume that at least one such family exists and for any pair of families $\{\gamma^1_{\tilde{\epsilon}}\}$ and $\{\gamma^2_{\hat{\epsilon}}\}$ with the previous properties, by posing 
     \begin{equation}\label{nf}
h^{p,t}_{\tilde{\epsilon},\hat{\epsilon}}(\tau,x)=p(\tau) + t \gamma^1_{\tilde{\epsilon}}(\tau,x) + (1-t)\gamma^2_{\hat{\epsilon}}(\tau,x)\ \ \text{ with } t \in [0,1],
     \end{equation}
we have the following properties:
\begin{itemize}
    \item[i)] for any pair $\{\gamma^1_{\tilde{\epsilon}}\}$ and $\{\gamma^2_{\hat{\epsilon}}\}$, possibly equal, there exists $\epsilon_0 >0$  such that, for every pair of sequences $\tilde{\epsilon}_n,\hat{\epsilon}_n \rightarrow0$ in $]0,\epsilon_0[$, the set
\begin{equation}\label{nfi}
A_{p}=\bigcup_{\substack{n \in \mathbb{N}\\t,\tau\in[0,1]}}\left(\gph h^{p,t}_{\tilde{\epsilon}_n,\hat{\epsilon}_n}(\tau,\cdot)\cap\Delta\right)
\end{equation}
    has compact closure;
    \item[ii)] each $\{\gamma_\epsilon\}$ is compact along convergent sequences on $[0,1] \times bd\:\Omega$ as $\epsilon \rightarrow 0$.
\end{itemize}

\noindent From now on, we denote by $\zeta([0,1], \Omega,p)$ all the set-valued maps $\Gamma$ in the introduced framework:
in particular, if there is no dependence on $\tau \in [0,1]$, that is, $\Gamma:\overline{\Omega} \m X$, each $\gamma_\epsilon:\overline{\Omega} \rightarrow X$, $p$ is fixed and $A_{p}=\bigcup_{\substack{n \in \mathbb{N}\\t\in[0,1]}}\left(\gph h^{p,t}_{\tilde{\epsilon}_n,\hat{\epsilon}_n}\cap\Delta\right)$, then we denote it by $\zeta(\Omega,p)$.
Throughout this section, each $\epsilon$-approximation is understood to have its range contained in a finite-dimensional subspace of $X$.\\

\noindent At this point, we formally define $D_s$ and, subsequently, to make sense, we prove its structural properties.

\begin{definition}\label{def2}
Let $T:\overline{\Omega} \m X$ be $\conv$-submap approximable, with $G$ its selection, and
$$
M=\{(I-\conv G, \Omega, p): \conv G \in \zeta(\Omega,p),\,\Omega \text{ is bounded open, }  p \notin (I-\conv G)(bd\:  \Omega) \}.
$$
For each $(I-\conv G, \Omega, p) \in M$, if $\{g_\epsilon\}$ is any family of $\epsilon$-approximations of $\conv G$ as in our framework, then
the degree function $D_{s}:M \rightarrow \mathbb{Z}$ is defined as
\begin{equation*}\label{limdeg}
    D_{s}(I-\conv G, \Omega, p)=\lim_{\epsilon \rightarrow 0} D(I-g_\epsilon, \Omega, p)= \lim_{\epsilon \rightarrow 0} \left(D_B((I-g_\epsilon)_{\restriction_{Y_\epsilon}}, \Omega \cap Y_\epsilon, p)\right).
\end{equation*}
\end{definition}

In the previous definition, one may also take $\{g_\epsilon\}$ as a family of finite-dimensional $\epsilon$-approximations of $G$, since each $g_\epsilon$ is then an $\epsilon$-approximation of $\conv G$ as well.
Anyway, in order to connect the classical theory (see, e.g., \cite{FiPe75, HuPa97}) with the proposed selection approach, we need to opportunely adapt the core results of \cite{CeLa69}.
We recall that $\varphi:\overline{\Omega}\rightarrow X$ is called \emph{vector field} if it is structured as a suitable perturbation of the identity, that is, if $\gamma:\overline{\Omega}\rightarrow X$,   one has
$$
\varphi:=I-\gamma\ \ \ \text{ so that }  \ \ \varphi(x):=x-\gamma(x)\ \ \ \ \forall x \in \overline{\Omega};
$$
additionally, $\varphi$ is said a \emph{finite dimensional} vector field if $\gamma$ is continuous and there exists a finite dimensional subspace $Y \subseteq X$ containing $\rg \gamma$.

\begin{lemma}\label{Lem3}
Let $T:\overline{\Omega} \m X$ be $\conv$-submap approximable, with $G$ its selection.
If $(I-\conv G,\Omega,p)\in M$ and $\{g_\epsilon\}$ is any family of $\epsilon$-approximations of $\conv G$ as in our framework, then 
\begin{enumerate}
\item the family $\{I-g_\epsilon\}$ consists of finite dimensional vector fields such that $d^*(\gph (I-g_\epsilon), \gph (I-\conv G)) \rightarrow 0$ as $\epsilon \rightarrow 0$;
\item for any $\epsilon$ sufficiently small, $p \notin (I-g_{\epsilon})(bd\:\Omega)$;
\item  for any $\{g_{\tilde{\epsilon}}\}$, $\{g_{\hat{\epsilon}}\}$ in our framework and sufficiently small $\tilde{\epsilon},\hat{\epsilon}$, then 
 $D(I-g_{\tilde{\epsilon}},\Omega,p)=D(I- g_{\hat{\epsilon}},\Omega,p)$ and $D_s$ is independent of the chosen family.
\end{enumerate}
\end{lemma}

\Proof$\ $\\
1. Since each $g_\epsilon$ is both continuous and has its range space contained in a finite-dimensional subspace of $X$, then $I-g_\epsilon$ is a finite-dimensional vector field.
We now verify $d^*(\gph (I-g_\epsilon), \gph (I-\conv G)) \rightarrow 0$ as $\epsilon \rightarrow 0$.
Let $(x,x-g_\epsilon(x)) \in \gph (I-g_\epsilon)$, as $(x,g_\epsilon(x)) \in \gph g_\epsilon$ and $d^*(\gph g_\epsilon, \gph \conv G) \rightarrow 0$, for any $\eta> 0$ and $\epsilon$ sufficiently small there exists $(x',y') \in \gph \conv G$ such that $\|x-x'\| \leq \eta$ and $\|g_\epsilon(x)-y'\| \leq \eta$.
Thus, focusing on the product space $\overline{\Omega} \times X$, one has that
\begin{equation*}
\|(x-g_\epsilon(x))-(x'-y'))\|= \|(x-x') - (g_\epsilon(x)-y')\| \leq \|x-x'\| + \|g_\epsilon(x)-y'\|\leq 2\eta.
\end{equation*}
Since $\max\{\|x-x'\|,\|(x-g_\epsilon(x))-(x'-y')\|\} \leq 2 \eta$, $\eta$ is arbitrarily small and $d^*(\gph g_\epsilon, \gph \conv G) \rightarrow 0$  as $\epsilon \rightarrow 0$, then $d^*(\gph (I-g_\epsilon), \gph (I-\conv G)) \rightarrow 0$.
\\
2. In (\ref{nf}), if we pose $\{\gamma^1_{\tilde{\epsilon}}\}=\{\gamma^2_{\hat{\epsilon}}\}=\{ g_\epsilon\}$  and $t=1$, then $h^{p,t}_{\tilde{\epsilon},\hat{\epsilon}}(x)= p +g_\epsilon(x) :=g_\epsilon^p(x)$. 
We suppose that there exist $\epsilon_n\rightarrow0$ and points $x_n \in bd\:\Omega$ such that $p=x_n -g_{\epsilon_n}(x_n)$. 
Since $\epsilon_n\rightarrow0$, there exists $N \in \mathbb{N}$ such that $\epsilon_n \in ]0,\epsilon_0[$ for all $n > N$:
in this way, one has
$$
x_n=p+g_{\epsilon_n}(x_n)  \ \ \text{ so that } \ \ \overline{\{(x_n, p+g_{\epsilon_n}(x_n))\}}_{n > N}=\overline{\{(x_n, x_n)\}}_{n > N} \subseteq \overline {A}_{p}.
$$
Thanks to the compactness of $\overline {A}_{p}$, taking a subsequence if necessary, we can assume that $x_n \rightarrow x_0 \in bd\:\Omega$:
in this way, it follows that
$$
(x_n, x_n-g_{\epsilon_n}(x_n))=(x_n,  p) \rightarrow (x_0, p).
$$
Now, as $\{g_{\epsilon_n}\}$ is such that $d^*(\gph g_{\epsilon_n}, \gph \conv G) \rightarrow 0$, then it follows that
$$
d^*(\gph (I-g_{\epsilon_n}), \gph (I- \conv G)) \rightarrow 0.
$$
Thus, as $(x_n,p) \in \gph (I-g_{\epsilon_n})$ for all $n$ and $(x_n,p)\rightarrow(x_0,p)$, according to Proposition \ref{Prop2}, $(x_0, p) \in \gph (I-\conv G)$, that is, $p \in (x_0- \conv G(x_0))$ with $x_0 \in bd\:\Omega$, which is a contradiction.\\
3.  In (\ref{nf}), if we pose $\{\gamma^1_{\tilde{\epsilon}}\}=\{g_{\tilde{\epsilon}}\}$ and $\{\gamma^2_{\hat{\epsilon}}\}=\{ g_{\hat{\epsilon}}\}$ , then $h^{p,t}_{\tilde{\epsilon},\hat{\epsilon}}(x)= p+ t g_{\tilde{\epsilon}}(x)+ (1-t)g_{\hat{\epsilon}}(x)$.
We suppose that there exist $\tilde{\epsilon}_n \rightarrow 0$, $\hat{\epsilon}_n \rightarrow 0$, $\{t_n\} \subset [0,1]$ and points $x_n \in bd\:\Omega$ such that  
\begin{equation}\label{equOm}
    p=x_n -(t_n g_{\tilde{\epsilon}_n}(x_n)+ (1-t_n) g_{\hat{\epsilon}_n}(x_n)).
\end{equation}
Since $\tilde{\epsilon}_n \rightarrow 0$ and $\hat{\epsilon}_n \rightarrow 0$, there exists $N \in \mathbb{N}$ such that $\tilde{\epsilon}_n, \hat{\epsilon}_n \in ]0,\epsilon_0[$ for all $n > N$:
in this way, one has $x_n=t_n g_{\tilde{\epsilon}_n}(x_n)+ (1-t_n) g_{\hat{\epsilon}_n}(x_n)+p$  so that 
$$
 \overline{\{(x_n, p+ t_n g_{\tilde{\epsilon}_n}(x_n)+ (1-t_n) g_{\hat{\epsilon}_n}(x_n))\}}_{n > N}=\overline{\{(x_n,x_n)\}}_{n > N}\subseteq \overline {A}_{p}.
$$
Thanks to the compactness of $\overline {A}_{p}$, taking a subsequence if necessary, we can assume that $x_n \rightarrow x_0 \in bd\:\Omega$:
in this way, it follows that
$$
(x_n, x_n-(t_n g_{\tilde{\epsilon}_n}(x_n)+ (1-t_n)g_{\hat{\epsilon}_n}(x_n)))=(x_n,  p) \rightarrow (x_0, p).
$$
Now, if we pose $\tilde{y}_n=g_{\tilde{\epsilon}_n}(x_n)$ and $\hat{y}_n=g_{\hat{\epsilon}_n}(x_n)$, taking a further subsequence if necessary, then $\tilde{y}_n\rightarrow \tilde{y}_0$, $\hat{y}_n \rightarrow \hat{y}_0$ (thanks to the compactness along convergent sequences in $bd\:\Omega$) and $t_n \rightarrow t_0 \in [0,1]$.
In this way, as $(x_n,\tilde{y}_n) \in \gph g_{\tilde{\epsilon}_n}$ and $(x_n,\tilde{y}_n) \rightarrow (x_0,\tilde{y}_0)$, then $(x_0,\tilde{y}_0) \in \gph \conv G$ according to Proposition \ref{Prop2};
in similar way, one get $(x_0,\hat{y}_0) \in \gph \conv G$ from which, thanks to the convexity, it follows that $t_0 \tilde{y}_0+(1-t_0)\hat{y}_0 \in \conv G(x_0)$.
From (\ref{equOm}), if we consider $ x_n-p= (t_n g_{\tilde{\epsilon}_n}(x_n)+ (1-t_n) g_{\hat{\epsilon}_n}(x_n))$, passing to the limit, then
$$
x_0-p= t_0 \tilde{y}_0+ (1-t_0) \hat{y}_0 \in \conv G(x_0),
$$
that is, $p \in (x_0-\conv G(x_0))$ with $x_0 \in bd\:\Omega$, which is a contradiction.
Thus, there exists $\bar{\epsilon}\in(0,\epsilon_0)$ such that
$$
p\notin
\left(I-tg_{\tilde\epsilon}
-(1-t)g_{\hat\epsilon}\right)
(\operatorname{bd}\Omega)
$$
for all $\tilde\epsilon,\hat\epsilon\in(0,\bar\epsilon)$ and $t\in[0,1]$.
Thus, by the homotopy invariance of $D$, it follows that
$$
D(I-g_{\tilde\epsilon},\Omega,p)=D(I- g_{\hat\epsilon},\Omega,p),
$$
which concludes the proof.
\qed

It is worthwhile to notice that point 3 of Lemma \ref{Lem3} implies that $D(I-g_\epsilon, \Omega, p)$ is eventually constant and its value is independent of the chosen approximation family whenever the pairwise requirements hold.
To cover these two facts in the proof at the same time, with abuse of notation, we denote by $\{g_{\tilde{\epsilon}}\}$ and $\{g_{\hat{\epsilon}}\}$ two pairwise $\epsilon$-approximation families of $\conv G$ so that:
\begin{itemize}
    \item[-] when $\{g_{\tilde{\epsilon}}\}$ and $\{g_{\hat{\epsilon}}\}$ refer to the same approximation family at two different parameters $\tilde{\epsilon}, \hat{\epsilon} >0$, it show that $D(I-g_\epsilon, \Omega, p)$ is \emph{eventually constant} as $\epsilon \rightarrow 0$; 
    \item[-] when $\{g_{\tilde{\epsilon}}\}$ and $\{g_{\hat{\epsilon}}\}$ refer to distinct approximation families, it shows that the \emph{limiting degrees coincide} whenever the requirements of point 3 hold for every pair. 
\end{itemize}

\begin{remark}\label{remark5}
In Lemma \ref{Lem3}, we need to opportunely adapt the structure of the set $A$ involved in the definition of $\epsilon$-compactness of $G$ due to the algebraic operations involved to pass to the limit and exclude boundary zeros:
indeed, in point 2 there is a suitable $p$-translation of the $\epsilon$-approximations, while in point 3 a suitable $p$-translation of suitable homotopy maps.
The necessity of this modification appears clear also in very simple cases:
for instance, if we consider $X=\ell_2$, $p \in X$ with $\|p\|=1$,  $G(=T):X \m X$ defined as $G(x)=\{x-\|x\|p\}$ and $g_\epsilon=G$ for all $\epsilon$, then 
$$
\overline{A}=\{(0,0)\} \ \ \text{is compact};
$$
instead, if we consider $g_\epsilon^p(x)=p+g_\epsilon(x)$ for all $x \in X$ and $\epsilon$, then
$$
\overline{A}=\{(x,x) \in X \times X:  \|x\|=1\}\ \ \text{is not compact}.
$$
Notice that, in point 2, if $p=0$, the diagonal compactness condition for $G$ is required along every sequence $\epsilon_n \rightarrow 0$.
Anyway, if $X$ is a Banach space, the compactness of $\conv G$ provides a sufficient condition for the $\epsilon$-approximation families used in Lemma \ref{Lem3}.
In general, the converse does not hold as the following example shows.
\end{remark}

\begin{example}
Let $X=\mathbb{R}$, $\Omega=]-1,1[$, $p=0$ and $G(=\conv G=T):\overline{\Omega}\m X$ defined as
\begin{equation*}
    G(x)=\begin{cases}
       \left[0,\frac{1}{2|x|}\right] \ \ \ \ \ if\ x\in [-1,1]\setminus \{0\}\\
       [0,\infty[\ \ \ \ \ \ \ \ if\ x=0
   \end{cases};
\end{equation*}
it is closed but neither compact nor $\alpha$-condensing and $p \notin (I-\conv G)(bd\:\Omega)=\left[-\frac{3}{2},-1\right] \cup \left[\frac{1}{2},1\right]$.
If we take two $\epsilon$-approximations of $G$, $\{g_{\tilde{\epsilon}}\}$ and $\{g_{\hat{\epsilon}}\}$, and any $\epsilon_0 >0$, then
$$
A_{p} \subseteq \{(x,x): x \in \overline{\Omega}\} \subset [-1,1] \times [-1,1]
$$
has compact closure.
In addition, each of them is compact along convergent sequences in $bd\:\Omega=\{-1,1\}$.
Indeed, let $\epsilon_n \rightarrow 0$ and any $x_n \rightarrow x_0$ on $bd\:\Omega$:
as there exists $N \in \mathbb{N}$ such that $\epsilon_n < \frac{1}{2}$ and $d^*(\gph g_{\epsilon_n},\gph G) < \epsilon_n$ for all $n \geq N$, there exists $(z_n,v_n) \in \gph G$ such that 
$$
\max\{|x_n-z_n|,|g_{\epsilon_n}(x_n)-v_n|\}<\epsilon_n;
$$
since $|x_n|=1$, $|z_n| \geq |x_n|-|x_n-z_n|>1-\epsilon_n >\frac{1}{2}$ and $v_n \in G(z_n)=\left[0,\frac{1}{2|z_n|}\right]$, then
$$
|g_{\epsilon_n}(x_n)| \leq |g_{\epsilon_n}(x_n)-v_n| + |v_n|< \epsilon_n + \frac{1}{2|z_n|} < \epsilon_n + \frac{1}{2(1-\epsilon_n)} \ \ \ \ \ \forall n \geq N, 
$$
that is, $\{g_{\epsilon_n}(x_n)\}$ admits a convergent subsequence being bounded in $\R$. 
Thus, as all the requirements of Lemma \ref{Lem3} are met, $D_s(I- \conv G, \Omega, p)$ could be easily computed being independent of the chosen family of $\epsilon$-approximations of $G$:
indeed, if we take $\{g_{\epsilon}\}$ with each $g_\epsilon(x)\equiv0$, then
$$
D_s(I- \conv G, \Omega, p)=\lim_{\epsilon \rightarrow 0} D(I-g_\epsilon, \Omega, p)=D(I, \Omega,p)=1.
$$
\end{example} 

Although it could appear technical at first sight, the proposed framework successfully embraces the analysis of set-valued maps that could not typically be addressed.
Thus, on the basis of Definition \ref{def2}, we provide the following important properties of solvability, normality, additivity and homotopy.

\begin{proposition}\label{prop6}
Let $T:\overline{\Omega} \m X$ be $\conv$-submap approximable, with $G$ its selection.
If $(I-\conv G,\Omega,p)\in M$, then the following statements hold.
\begin{enumerate}
    \item $D_s(I-\conv G, \Omega,p)\neq0$ implies there exists $x_0 \in \Omega$ such that $p \in (x_0-\conv G(x_0)) \subseteq (x_0-T(x_0))$;
    \item $D_s(I-\conv G,\Omega,p)=1$, whenever $\conv{G}(x)=\{0\}$ for all $x \in \overline{\Omega}$ and $p \in \Omega$;
    \item $D_s(I-\conv G, \Omega,p)=D_s(I-\conv G_{\restriction_{\overline{\Omega}_1}}, \Omega_1,p)+D_s(I-\conv G_{\restriction_{\overline{\Omega}_2}}, \Omega_2,p)$ whenever $\Omega_1$ and $\Omega_2$ are disjoint open subsets of $\Omega$ such that $p\notin (I-\conv G)(\overline{\Omega}\setminus (\Omega_1 \cup \Omega_2))$ and there exists a family $\{g_\epsilon\}$ of $\epsilon$-approximations of $\conv G$ on $\overline\Omega$ such that $\{g_{\epsilon}\}_{\restriction_{\overline{\Omega}_i}}$ $\epsilon$-approximations of $\conv G_{\restriction_{\overline{\Omega}_i}}$, with $\conv G_{\restriction_{\overline{\Omega}_i}} \in \zeta(\Omega_i,p)$ for $i=1,2$.
    \item $D_s(I-\conv \widetilde G(\tau,\cdot),\Omega,p(\tau))$ is independent of $\tau\in[0,1]$ if $H:[0,1] \times \overline{\Omega} \m X$ is $\conv$-submap approximable, with $\widetilde{G}$ its selection such that $\conv \widetilde{G} \in \zeta([0,1],\Omega,p)$, and $(I-\conv \widetilde G(\tau,\cdot),\Omega,p(\tau))\in M$ for every $\tau \in [0,1]$. 
\end{enumerate}
\end{proposition}

\Proof$\  $\\
1. By definition, $D_{s}(I-\conv G, \Omega, p)=\lim_{\epsilon \rightarrow 0} D(I-g_\epsilon, \Omega, p)$:
thus, as $D_{s}(I-\conv G, \Omega, p)\neq 0$, for $\epsilon_n$ sufficiently small with $\epsilon_n \rightarrow 0$, one has $D(I-g_{\epsilon_n}, \Omega, p)\neq 0$ so that there exists $x_n$ such that $p=x_n-g_{\epsilon_n}(x_n)$ for all $n$.
Since $\epsilon_n\rightarrow0$, there exists $N \in \mathbb{N}$ such that $\epsilon_n \in ]0,\epsilon_0[$ for all $n > N$:
in this way, one has
$$
x_n=p+ g_{\epsilon_n}(x_n) \ \ \text{ so that } \ \ \overline{\{(x_n, p+g_{\epsilon_n}(x_n))\}}_{n > N}=\overline{\{(x_n, x_n)\}}_{n > N} \subseteq \overline {A}_{p}.
$$
Thanks to the compactness of $\overline {A}_{p}$, taking a subsequence if necessary, we can assume that $x_n \rightarrow x_0$ so that $ (x_n, x_n-g_{\epsilon_n}(x_n))=(x_n,  p) \rightarrow (x_0, p)$.
Since $d^*(\gph g_{\epsilon_n},\gph \conv G) \rightarrow 0$, it follows that $d^*(\gph (I-g_{\epsilon_n}),\gph (I-\conv G)) \rightarrow 0$ thanks to point 1 in Lemma \ref{Lem3}.
Thus, as $(x_n,p) \in \gph (I-g_{\epsilon_n})$ for all $n$ and $(x_n,p)\rightarrow(x_0,p)$, according to Proposition \ref{Prop2}, $(x_0, p) \in \gph (I-\conv G) \subseteq \gph (I-T)$ with $x_0 \in \Omega$ because $p \notin (I- \conv G)(bd\:  \Omega)$.\\
2. If $\conv G(x)=\{0\}$ for all $x \in \overline{\Omega}$, then for each $\epsilon>0$ one can consider $g_\epsilon$ defined as $g_\epsilon(x)=0$ for all $x \in \overline{\Omega}$ with all the desirable properties to have a finite-dimensional vector field for which the classical theory holds, that is
$$
D_{s}(I-\conv G, \Omega, p)=\lim_{\epsilon \rightarrow 0} D(I-g_\epsilon, \Omega, p)=\lim_{\epsilon \rightarrow 0} D(I, \Omega, p)=1.
$$
3. Let $(\overline{\Omega}\setminus (\Omega_1 \cup \Omega_2)):=C$ and $\{g_\epsilon\}$ be the family of the statement.
Since $C$ is closed and $p \notin (I-\conv G)(C)$, then $p \notin (I-g_\epsilon)(C)$ for all sufficiently small $\epsilon$ by using similar arguments used in point 2 of Lemma \ref{Lem3}, with $C$ in place of $bd\:\Omega$.
For each sufficiently small $\epsilon$, if $Y_\epsilon \subseteq X$ is the finite-dimensional subspace containing $\rg g_\epsilon$ and $p$ (and, so, also $\rg {g_{\epsilon}}_{\restriction_{\overline{\Omega_i}}}$ for $i=1,2$), then all the three degrees can be computed following (\ref{DefBdeg}).
Since $p \notin (I-g_\epsilon)(C)$, every solution $x=p+g_\epsilon(x)$ in $\Omega \cap Y_\epsilon$ belongs to one of the disjoint open sets $\Omega_i \cap Y_\epsilon$ so that, from the additivity property of $D_B$, one has
$$
D(I-g_\epsilon, \Omega,p)=D(I-{g_{\epsilon}}_{\restriction_{\overline{\Omega_1}}}, \Omega_1,p)+ D(I-{g_{\epsilon}}_{\restriction_{\overline{\Omega_2}}}, \Omega_2,p).
$$
In this way, from point 3 of Lemma \ref{Lem3}, one has
\begin{equation*}
    \begin{split}
        D_{s}(I-\conv G, \Omega, p)&=\lim_{\epsilon \rightarrow 0} D(I-g_\epsilon, \Omega, p)\\
        &=\lim_{\epsilon \rightarrow 0} D(I-{g_{\epsilon}}_{\restriction_{\overline{\Omega_1}}}, \Omega_1,p)+\lim_{\epsilon \rightarrow 0} D(I-{g_{\epsilon}}_{\restriction_{\overline{\Omega_2}}}, \Omega_2,p)\\
        &=D_s(I-\conv G_{\restriction_{\overline{\Omega}_1}}, \Omega_1,p)+D_s(I-\conv G_{\restriction_{\overline{\Omega}_2}}, \Omega_2,p).
    \end{split}
\end{equation*}
4. Let $\{\tilde{g}_\epsilon\}$ $\epsilon$-approximations of $\conv \widetilde{G}$, with each $\tilde{g}_\epsilon:[0,1] \times \overline{\Omega} \rightarrow X$:
we have to opportunely replicate  Lemma \ref{Lem3}.
For any $\tau \in [0,1]$, as there exists a  finite dimensional subspace $Y_\epsilon \subseteq X$ containing $\rg \tilde{g}_\epsilon$, then also each $\{I-\tilde{g}_\epsilon(\tau, \cdot)\}$ is a finite dimensional vector field and $d^*(\gph (I-\tilde{g}_\epsilon), \gph (I-\conv \widetilde{G})) \rightarrow 0$ as $\epsilon \rightarrow 0$.
Moreover, for $\epsilon$ sufficiently small, we verify that 
\begin{equation}\label{boundcond}
   p(\tau) \notin (I-\tilde{g}_{\epsilon}(\tau, \cdot))(bd\:\Omega) \ \ \ \forall \tau \in [0,1]. 
\end{equation}
To this goal, if we pose $\{\gamma^1_{\tilde{\epsilon}}\}=\{\gamma^2_{\hat{\epsilon}}\}=\{ \tilde{g}_\epsilon\}$  and $t=1$ in (\ref{nf}), then $h^{p,t}_{\tilde{\epsilon},\hat{\epsilon}}(\tau,x)= p(\tau) +\tilde{g}_\epsilon(\tau,x) :=\tilde{g}_\epsilon^p(\tau,x)$.
We suppose that there exist $\epsilon_n\rightarrow0$, $\{\tau_n\} \subset [0,1]$ and points $x_n \in bd\:\Omega$ such that $p(\tau_n)=x_n -\tilde{g}_{\epsilon_n}(\tau_n, x_n)$. 
Since $\epsilon_n\rightarrow0$, there exists $N \in \mathbb{N}$ such that $\epsilon_n \in ]0,\epsilon_0[$ for all $n > N$:
in this way, one has $x_n=p(\tau_n)+\tilde{g}_{\epsilon_n}(\tau_n, x_n)$ so that
$$
\overline{\{(x_n, p(\tau_n)+\tilde{g}_{\epsilon_n}(\tau_n, x_n))\}}_{n > N}=\overline{\{(x_n, x_n)\}}_{n > N} \subseteq \overline {A}_{p}.
$$
Thanks to the compactness of $\overline {A}_{p}$ and of $[0,1]$, by using similar arguments to point 2 in Lemma \ref{Lem3}, condition (\ref{boundcond}) is met:
thus, it follows that 
$$
D(I-\tilde{g}_\epsilon(\tau, \cdot), \Omega, p(\tau)) \ \ \text{is independent of } \tau \in [0,1].
$$
Now, we want to opportunely replicate point 3 of Lemma \ref{Lem3}. 
To this goal, we pose $\{\gamma^1_{\tilde{\epsilon}}\}=\{\tilde{g}_{\tilde{\epsilon}}\}$ and $\{\gamma^2_{\hat{\epsilon}}\}=\{ \tilde{g}_{\hat{\epsilon}}\}$ in (\ref{nf})-(\ref{nfi}) and we suppose that there exist $\tilde{\epsilon}_n \rightarrow 0$, $\hat{\epsilon}_n \rightarrow 0$, $\{t_n\},\; \{\tau_n\} \subset [0,1]$ and points $x_n \in bd\:\Omega$ such that  
\begin{equation*}
p(\tau_n)=x_n -(t_n \tilde{g}_{\tilde{\epsilon}_n}(\tau_n,x_n)+ (1-t_n) \tilde{g}_{\hat{\epsilon}_n}(\tau_n,x_n)).
\end{equation*}
Since $\tilde{\epsilon}_n \rightarrow 0$ and $\hat{\epsilon}_n \rightarrow 0$, there exists $N \in \mathbb{N}$ such that $\tilde{\epsilon}_n, \hat{\epsilon}_n \in ]0,\epsilon_0[$ for all $n > N$:
in this way, $x_n=p(\tau_n)+t_n \tilde{g}_{\tilde{\epsilon}_n}(\tau_n,x_n)+ (1-t_n) \tilde{g}_{\hat{\epsilon}_n}(\tau_n,x_n)$  so that 
$$
 \overline{\{(x_n, p(\tau_n)+t_n \tilde{g}_{\tilde{\epsilon}_n}(\tau_n,x_n)+ (1-t_n) \tilde{g}_{\hat{\epsilon}_n}(\tau_n,x_n)\}}_{n > N}=\overline{\{(x_n,x_n)\}}_{n >N}\subseteq \overline {A}_{p}.
$$
Thanks to the compactness of $\overline {A}_{p}$ and the compactness along convergent sequences on $bd\:\Omega$ of $\{\tilde{g}_{\tilde{\epsilon}}\}$ and $\{\tilde{g}_{\hat{\epsilon}}\}$, the statement follows by using similar arguments to point 3 in Lemma \ref{Lem3}.
\qed

At this point, we prove a version of the famous \emph{Leray-Schauder theorem of the alternatives} in the framework we are proposing. 

\begin{theorem}
Let $T:\overline{\Omega} \m X$ be $\conv$-submap approximable, with $G$ its selection, and $\conv G \in \zeta(\Omega,0)$ with
$\{g_\epsilon\}$ is a family of $\epsilon$-approximations of $\conv G$.
If $0 \in \Omega$, $\rg \conv G$ is bounded and there exists $\epsilon_0>0$ such that for every sequence $\epsilon_n \rightarrow 0$ in $]0,\epsilon_0[$, by posing $\tilde{g}_\epsilon(\tau,x):=\tau g_\epsilon(x)$, $A_{0}=\bigcup_{\substack{n \in \mathbb{N}\\\tau\in[0,1]}}\left(\gph\widetilde g_{\epsilon_n}(\tau,\cdot)\cap\Delta\right)$ has compact closure, then one of the following statements holds:
 \begin{enumerate}
     \item $\emptyset \neq \fix \conv G$ ($\subseteq \fix T$);
     \item there exist $\lambda >1$ and $x \in bd\: \Omega$ such that $\lambda x \in \conv G(x)$ $( \subseteq T(x))$.
 \end{enumerate}
\end{theorem}

\Proof
If statement 2 holds, then the proof is finished.
Instead, we suppose that statement 2 does not hold and introduce $\Lambda:[0,1]\times \overline{\Omega} \m X$ defined as
$$
\Lambda(\tau,x)=x-\tau \conv G(x).
$$
Firstly, we verify that 
\begin{equation}\label{bct2}
0 \notin \Lambda([0,1], bd \: \Omega).
\end{equation}
If $\tau=1$, then $\Lambda(1,x)=x-\conv G(x)$:
in this case, if $x \in bd\: \Omega$ is such that $0 \in \Lambda(1,x)$, then the statement 1 holds.
Thus, without loss of generality, we can assume that $0 \notin \Lambda(1,bd\:\Omega)$.
If $\tau=0$, then $\Lambda(0,x)=x$:
since $0$ belongs to the open set $\Omega$, it follows that $x \neq 0$, that is, $0 \notin \Lambda(0,bd\:\Omega)$.
Instead, if $\tau \in ]0,1[$, then $0 \in \Lambda(\tau, x)$ means that $\frac{1}{\tau}x \in \conv G(x)$:
since $\tau \in ]0,1[$, if we pose $\frac{1}{\tau}=\lambda$, then $\lambda>1$ and for any $x \in bd\: \Omega$ we would get a contradiction.
Thus, also in this case, $0 \notin \Lambda(]0,1[, bd \: \Omega)$ so that condition (\ref{bct2}) holds in any case.

Now, if we pose $\widetilde{G}(\tau,x):=\tau \conv G(x)$, for any $(x,y) \in \gph \widetilde{G}(\tau,\cdot)$ there exists $v \in \conv G(x)$ such that $y=\tau v \in \tau \conv G(x)$:
 we prove the closedness of $ \widetilde{G}$.
Let $(\tau_n,x_n,y_n) \rightarrow(\tau, x,y)$, with $y_n \in  \widetilde{G}(\tau_n,x_n)$:
if $\tau >0$, $v_n=\frac{y_n}{\tau_n} \rightarrow \frac{y}{\tau}$ eventually so that $y \in  \widetilde{G}(\tau,x)$;
instead, if $\tau=0$, from the boundedness of $\rg \conv G$ one gets $y=0 \in  \widetilde{G}(0,x)=\{0\}$.
Additionally, as the continuity of each $\tilde{g}_\epsilon$ (and the inclusion of its range into a finite-dimensional subspace) follows from the ones of the corresponding $g_\epsilon$, we prove that $d^*(\gph \tilde{g}_\epsilon(\tau,\cdot),\gph \widetilde{G}(\tau,\cdot))<\epsilon$.
If we consider $(x, \tau g_\epsilon(x)) \in \gph \tilde{g}_\epsilon(\tau,\cdot)$ and $(x', \tau v') \in \gph \widetilde{G}(\tau,\cdot)$ with $v' \in \conv G(x')$, since $\|\tau g_\epsilon(x)- \tau v'\|=\tau \|g_\epsilon(x)- v'\| \leq \| g_\epsilon(x)-v'\|$ for $\tau \in [0,1]$, then
$$
\max \{\|x-x'\|, \|\tau g_\epsilon(x)- \tau v'\|\} \leq \max \{\|x-x'\|, \| g_\epsilon(x)-v'\|\}
$$
so that 
\begin{equation}\label{distanceth2}
    \begin{split}
  d^*(\gph \tilde{g}_\epsilon(\tau,\cdot), \gph \widetilde{G}(\tau,\cdot))&=\sup_{(x,\tau g_\epsilon(x))} \inf_{(x',\tau v')}\max \{\|x-x'\|, \|\tau g_\epsilon(x)- \tau v'\|\} \\
  &\leq \sup_{(x,g_\epsilon(x))} \inf_{(x',v')}\max \{\|x-x'\|, \| g_\epsilon(x)- v'\|\}\\
  &=d^*(\gph g_\epsilon, \gph \conv G)< \epsilon
    \end{split}
\end{equation}
and $d^*(\gph \tilde{g}_\epsilon, \gph \widetilde{G}) \rightarrow 0$ as $\epsilon \rightarrow 0$, uniformly for $\tau \in[0,1]$.
At this point, for all $\epsilon>0$ sufficiently small, we have that 
$$
0 \neq x-\tilde{g}_\epsilon (\tau,x)\ \ \ \ \ \forall (\tau,x) \in [0,1] \times bd\:\Omega. 
$$
Indeed, by using similar arguments to point 2 in Lemma \ref{Lem3}, the required conditions follow from the closedness of $ \widetilde{G}$, condition (\ref{bct2}) and (\ref{distanceth2}).
Thus, for $\epsilon$ sufficiently small and since the homotopy $I-\tilde{g}_\epsilon$ is admissible on $\Omega \cap Y_\epsilon$,  we get
$$
D(I-g_\epsilon, \Omega,0)=D(I-\tilde{g}_\epsilon(1,\cdot), \Omega,0)=D(I-\tilde{g}_\epsilon(0,\cdot), \Omega,0)=D(I, \Omega,0)=1
$$
thanks to the properties of homotopy invariance and normalization of $D_B$. 
Thus, $D_s(I-\conv G, \Omega,0)=1$ and statement 1 follows from point 1 of Proposition \ref{prop6}.
\qed
\\

In light of all remarked up to now, the next result follows as a consequence.

\begin{corollary}\label{Corol1}
Let $X$ be a Banach space, with $\Omega \subset X$ open bounded such that $0 \in \Omega$, $T:\overline{\Omega} \m X$ $\conv$-submap approximable, with $G$ its selection.
If $\conv G$ is compact, then one of the following statements holds:
 \begin{enumerate}
     \item $\emptyset \neq \fix \conv G$ ($\subseteq \fix T$);
     \item there exist $\lambda >1$ and $x \in bd\: \Omega$ such that $\lambda x \in \conv G(x)$ $( \subseteq T(x))$.
 \end{enumerate}
\end{corollary}

\subsection{Application to ODEs}\label{Section3.2}
\begin{figure}[h]
    \centering
    \includegraphics[width=1.0\linewidth]{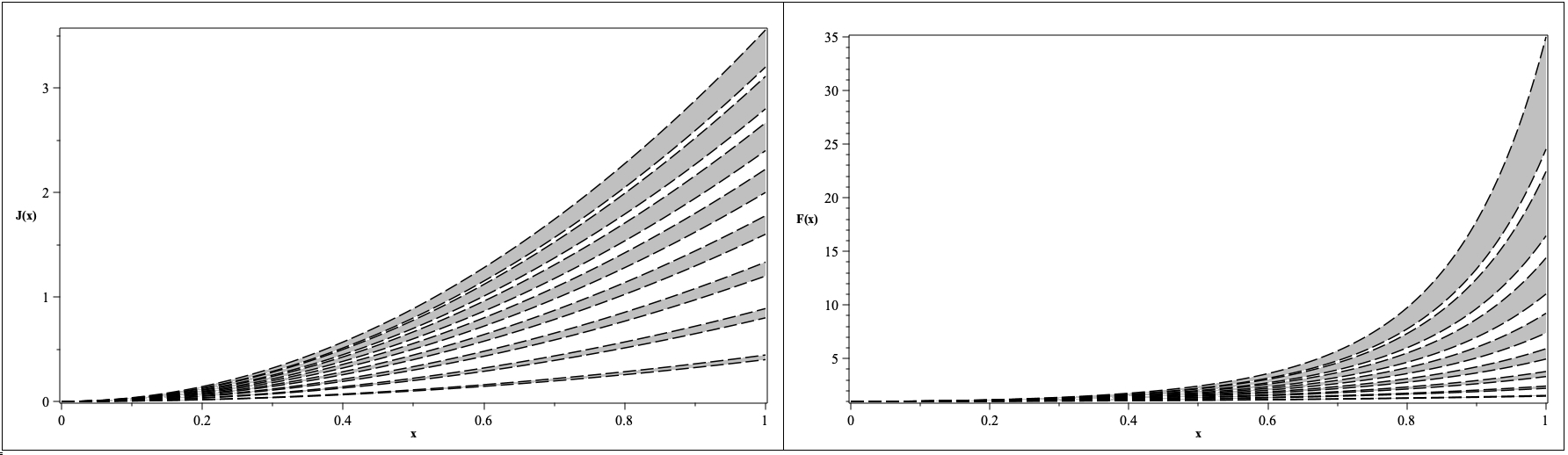}
    \caption{$\gph J$ and $\gph F$}
    \label{gphj}
\end{figure}

To conclude, we support the results developed so far with a not too technical application:
we propose the study of a suitable differential inclusion problem via Corollary \ref{Corol1}.
Firstly, we consider the set-valued map $F:\mathbb{R} \m \mathbb{R}$ defined as
\begin{equation*}
 F(x)=\{ e^v: v \in {J(x)}\},\ \text{ with } J(x)=\begin{cases}
    \bigcup_{n=1}^{8}  \Bigl]\frac{2n}{5}x^{2}, \frac{4n}{9}x^{2}\Bigr[ & \text{if } x\neq 0,\\
    \{0\} & \text{if } x=0,
 \end{cases}      
\end{equation*}
whose graphs are illustrated in Figure~\ref{gphj}.
Now, we introduce the following Boundary Value Problem (BVP, for brevity) as our target:
 \begin{equation*}
  \label{BVPex}
 \left\{
\begin{array}{l}
   -u''(t)\in F(u(t)),\  \text{ a.e. } t\in [0,1], \\
u(0)=u(1)=0. 
\end{array}
\right.
\end{equation*}
Note that $F$ has neither convex nor closed values, while the considered BVP is a second-order autonomous differential inclusion with homogeneous Dirichlet conditions, to which we associate the Hammerstein integral inclusion
\begin{equation*}
u(t) \in \int_{0}^{1} k(t,s) F(u(s)) \, ds:=T(u)(t),\ \ \text{ where }\ k(t,s):=
\begin{cases}
s(1-t), & s\leq t,\\
t(1-s), & s>t,
\end{cases}
\end{equation*}
denotes the Green's function associated with the linear BVP
 \begin{equation*}
  \label{BVPexlin}
 \left\{
\begin{array}{l}
   -u''(t)= l(t),\  \text{ a.e. } t\in [0,1],\\
u(0)=u(1)=0.
\end{array}
\right.
\end{equation*}
Thus, if we identify $(C([0,1]), \| \cdot \|_\infty)$ with $\|u\|_\infty:=\max_{t\in [0,1]} |u(t)|$ as our Banach space $X$ and  
$$
S^1_F(u)=\{f \in L^1([0,1],\mathbb{R}): f(t) \in F(u(t)) \text{ a.e. } t\in [0,1]\}
$$
the set of $L^1$-selections of the set-valued map $t \rightarrow F(u(t))$, then the introduced integral operator $T:X \m X$ is defined as 
\begin{equation*}
   T(u)=\left\{ y \in X : y(t) = \int_{0}^{1} k(t,s)  f(s) \, ds, \text{ with } f \in S^1_F(u)\right\}.
\end{equation*}
Notice that, in our case, every measurable selection of $t \rightarrow F(u(t))$ automatically belongs to $S^1_F(u)$. Indeed, for any $u \in X$ and any measurable function $f$ such that $f(t) \in F(u(t))$ a.e. $t\in [0,1]$, we have
$$
|f(t)| \leq \sup F(u(t))\leq e^{\frac{32}{9}\|u\|_\infty^2},
$$
so that $f \in L^\infty([0,1],\mathbb{R}) \subset L^1([0,1],\mathbb{R})$, that is, $f \in S^1_F(u)$.
Anyway, from the pioneering work \cite{LaOp65} of Lasota-Opial (see also \cite{CiPi23} for some recent use of it), it is well known that $T$ is upper semicontinuous, compact with nonempty convex compact values under suitable assumptions on $F$ (which, in turn, suitably reflect on $S^1_F(u)$):
for instance, the closedness and the convexity of its values are (among others) commonly required.
In our case, the integral operator \emph{$T$ has neither convex nor closed values}, invalidating the usage of classical results.
Indeed, if we take $u \in X$ such that $u(t)=1$ for all $t \in [0,1]$, then,  for any constant $c \in F(1)$, one has that $f(t)\equiv c$ belongs to $S^1_F(1)$ and $y(t)= \int_0^1k(t,s)c \,ds=c \frac{t(1-t)}{2} \in T(1)$. 
However, if we choose $z_1=e^{0.42}$ and $z_2=e^{0.84}$, then one has $z_1,z_2 \in F(1)$ and $z_1\frac{t(1-t)}{2}, z_2\frac{t(1-t)}{2} \in T(1)$ but $\frac{z_1+z_2}{2} \notin F(1)$ and $\frac{z_1+z_2}{2}\frac{t(1-t)}{2} \notin T(1)$:
indeed, if $\frac{z_1+z_2}{2}\frac{t(1-t)}{2} \in T(1)$, then there would exist $f \in S^1_F(1)$ such that $-\left(\frac{z_1+z_2}{2}\frac{t(1-t)}{2}\right)''=f(t)$, that is, $f(t)= \frac{z_1+z_2}{2}$ a.e. in $[0,1]$ but $f(t) \notin F(1)$.
Instead, if we take $z_n=e^{0.4} + \frac{1}{100n}$, then $z_n \in F(1)$ and $z_n\frac{t(1-t)}{2} \in T(1)$:
in particular, the latter sequence converges uniformly to $e^{0.4}\frac{t(1-t)}{2}$ being in $(C([0,1]), \| \cdot \|_\infty)$.
Thus, if we assume that $T$ has closed values, then $e^{0.4}\frac{t(1-t)}{2} \in T(1)$ and it would follow that $-\left(e^{0.4}\frac{t(1-t)}{2}\right)''=e^{0.4} \in F(1)$ a.e. in $[0,1]$ but it is not possible as $0.4 \notin J(1) \implies e^{0.4} \notin F(1) \implies e^{0.4}\frac{t(1-t)}{2} \notin T(1)$.

Anyway, to overcome this limitation, we focus on $\widetilde{F}:\R \m \R$, a selection of $F$, defined as
\begin{equation*}
 \widetilde{F}(x)=\Bigl[e^{0.41x^{2}}, e^{0.43x^{2}}\Bigr]
 \end{equation*}    
and $G(u)=\left\{ y \in X : y(t) = \int_{0}^{1} k(t,s)  \widetilde{f}(s) \, ds, \text{ with } \widetilde{f} \in S^1_{\widetilde{F}}(u)\right\}$ represents its associated integral operator.
In this way, through the next result, we are able to guarantee the existence of solutions to the BVP:
it is proved by combining the application of well-known classical results (\cite[Theorem 2]{LaOp65} and \cite[Theorem 1]{Ce69}) with Corollary \ref{Corol1}.

\begin{theorem}\label{BVP}
If we consider $T$ restricted to $\overline{B} \subseteq X$, then the BVP admits at least two non-negative, non-trivial solutions.
\end{theorem}

\Proof
 To prove the thesis, we need to verify that: i) $T$ is $\conv$-submap approximable relative to $\overline{B} \subseteq X$, with $G$ its selection such that $\conv G$ is compact; ii) condition 2 of Corollary \ref{Corol1} does not hold; 
    iii) the BVP has at least two non-negative, non-trivial solutions.\\
    
    \noindent \emph{Claim i):} it is sufficient to verify that $G$ is upper
semicontinuous, compact with nonempty convex compact values.
Firstly, we prove that $G$ is compact via classical Arzel\'a-Ascoli arguments:
as we begin by verifying that $G$ sends bounded sets into bounded sets, it is enough to prove that $G(\overline{B})$ is bounded.
From the boundedness of $\overline{B}$, $\|u\|_{\infty} \leq 1$ for all $u \in \overline{B}$.
Thus, let $u \in \overline{B}$ and $y \in G(u)$, for all $t \in [0,1]$ and $\widetilde{f} \in S^1_{\widetilde{F}}(u)$, we have
$$
|y(t)|\leq \int_{0}^{1} k(t,s) | \widetilde{f}(s)| \, ds \leq e^{0.43}\int_{0}^{1} k(t,s) \, ds \leq \frac{e^{0.43}}{8} \implies \|y\|_{\infty}\leq \frac{e^{0.43}}{8},
$$
and this estimate does not depend on the specific choice of $u \in \overline{B}$ or $y \in G(u)$.
In addition, we need to prove that $G$ sends bounded sets into equicontinuous sets.
Thus, let $t_1, t_2 \in [0,1]$, $t_1 < t_2$, $u \in \overline{B}$ and $y \in G(u)$, using standard arguments we get
$$
|y'(t)|\leq \int_{0}^{t} s |\widetilde{f}(s)| \, ds + \int_{t}^{1} (1-s) |\widetilde{f}(s)| \, ds \leq e^{0.43} (t^2-t +\frac{1}{2})\implies \|y'\|_{\infty}\leq \frac{e^{0.43}}{2}
$$
so that, by the mean value theorem, we have
$$
|y(t_1)-y(t_2)| \leq \|y'\|_{\infty}|t_1-t_2| \leq \frac{e^{0.43}}{2}|t_1-t_2|;
$$
this estimate does not depend on the specific choice of $u \in \overline{B}$ or $y \in G(u)$ and it is such that $|y(t_1)-y(t_2)|\rightarrow 0$ as $t_1 \rightarrow t_2$.
In this way, $G$ is compact according to the Arzel\'a-Ascoli theorem. 
Subsequently, according to \cite[Theorem 2]{LaOp65} and the closed graph theorem, it follows that $G$ is upper
semicontinuous with nonempty convex compact values:
in particular, \cite[Theorem 2]{LaOp65} guarantees that $G$ is closed with nonempty closed convex values since $\widetilde{F}$ is upper semicontinuous with nonempty compact convex values and, evaluating it on $\overline{B} \subseteq X$, we obtain the following uniform bound
$$
\sup_{u \in \overline{B}} \left(\sup_{t \in [0,1]}|\widetilde{F}(u(t))|\right)=\sup_{u \in \overline{B}} \left(\sup_{t \in [0,1]}e^{0.43u^2(t)}\right)=e^{0.43},
$$
which satisfies requirement (iii) of  \cite[Theorem 2]{LaOp65} on the restricted domain by posing, using the nomenclature of the quoted result, $\alpha(t)\equiv e^{0.43}$, $\beta(t)\equiv 0$, $q=0$, $p_1=+\infty$ and $p_2=1$ (notice that $C([0,1])$ is a closed subspace of $L^\infty([0,1],\R)$ endowed with the same topology).
Thus, by combining these properties with \cite[Theorem 1]{Ce69}, the claim follows.\\
\emph{Claim ii):} by contradiction, we suppose that there exist $\lambda >1$ and $u \in bd\: \overline{B}$ such that $\lambda u \in G(u)$.
In this way, for all $t \in [0,1]$ and $\widetilde{f} \in S^1_{\widetilde{F}}(u)$, we have
$$
|\lambda u(t)|\leq \int_{0}^{1} k(t,s) | \widetilde{f}(s)| \, ds \leq e^{0.43}\int_{0}^{1} k(t,s) \, ds \ \implies \|\lambda u\|_{\infty}\leq \frac{e^{0.43}}{8}< 1.
$$
Thus, as $u \in bd\: \overline{B}$ we get $\lambda <1$, which is a contradiction.
From this fact, in combination with Claim i) and Corollary \ref{Corol1}, we get $\emptyset \neq \fix G$ ($\subseteq \fix T$), that is, the considered BVP admits at least one solution 
$u_1(t) \in \int_{0}^{1} k(t,s) \widetilde{F} (u_1(s))\, ds$, with  $\|u_1\|_\infty \leq 1$.\\
\emph{Claim iii):} the non-negativity of the solutions follows from the non-negativity of the Green's function and the non-negativity of the values of $F$. Now, note that
$$
u_1\Bigl(\frac{1}{2}\Bigr) \in \int_{0}^{1} k\Bigl(\frac{1}{2},s\Bigr) \widetilde{F} (u_1(s))\, ds,
$$ 
and, therefore, we have
\begin{equation*}
\begin{split}
1> \frac{e^{0.43}}{8}\geq \int_{0}^{1} k\Bigl(\frac{1}{2},s\Bigr) e^{0.43u^2_1(s)}\,ds &\geq u_1\Bigl(\frac{1}{2}\Bigr) \geq \int_{0}^{1} k\Bigl(\frac{1}{2},s\Bigr)  e^{0.41u^2_1(s)}\,ds\\
&\geq \int_{0}^{1} k\Bigl(\frac{1}{2},s\Bigr) \,ds=\frac{1}{8}>0,
\end{split}
\end{equation*}
which yields
$$0<\|u_1\|_\infty \leq 1.$$
In a similar way, by considering the submap $\widehat{F}$ of $F$ when $n=2$ (and the relative integral operator $\widehat{G}$) defined as
\begin{equation*}
 \widehat{F}(x)=\Bigl[e^{0.81x^{2}}, e^{0.87x^{2}}\Bigr]
 \end{equation*}  
we get a $u_2 \in \fix \widehat{G}$ with 
$$0<\|u_2\|_\infty \leq 1.$$
Now, we prove that $u_1 \neq u_2$:
by contradiction, if we suppose that $u_1=u_2:=u$, then one gets
\begin{equation*}
\begin{split}
u \Bigl(\frac{1}{2}\Bigr) &\geq \int_{0}^{1} k\Bigl(\frac{1}{2},s\Bigr)  e^{0.81u^2(s)}\,ds \\ &\geq \int_{0}^{1/4} k\Bigl(\frac{1}{2},s\Bigr) e^{0.81u^2(s)}\,ds+\int_{1/4}^{3/4} k\Bigl(\frac{1}{2},s\Bigr) e^{0.81u^2(s)}\,ds +\int_{3/4}^{1} k\Bigl(\frac{1}{2},s\Bigr) e^{0.81u^2(s)}\,ds
\end{split}
\end{equation*}
and, at the same time
$$
\int_{0}^{1/4} k\Bigl(\frac{1}{2},s\Bigr) e^{0.81u^2(s)}\,ds+\int_{1/4}^{3/4} k\Bigl(\frac{1}{2},s\Bigr) e^{0.43u^2(s)}\,ds+\int_{3/4}^{1} k\Bigl(\frac{1}{2},s\Bigr) e^{0.81u^2(s)}\,ds\geq u \Bigl(\frac{1}{2}\Bigr).
$$
In this way, since
$$
\int_{1/4}^{3/4} k\Bigl(\frac{1}{2},s\Bigr) e^{0.81u^2(s)}\,ds > \int_{1/4}^{3/4} k\Bigl(\frac{1}{2},s\Bigr) e^{0.43u^2(s)}\,ds
$$
with
$$
\int_{1/4}^{3/4} k\Bigl(\frac{1}{2},s\Bigr) e^{0.43u^2(t)}\,ds\geq \int_{1/4}^{3/4} k\Bigl(\frac{1}{2},s\Bigr)\,ds=\frac{3}{32}>0,
$$
 we get a contradiction, that is, we have proved that
$$
\exists u_1 \in \fix G (\subseteq \fix T) \text{ and } u_2 \in \fix \widehat{G} (\subseteq \fix T)  \text{ with } u_1 \neq u_2\neq 0.
$$
\qed
\begin{remark}
For simplicity, in Theorem~\ref{BVP} we have proved
the existence of at least two solutions.
However, by choosing countably many suitable submaps
of $F$, with pairwise disjoint values for $x\neq 0$,
the same argument yields the existence of countably
infinitely many distinct solutions.
\end{remark}


\section{Conclusions}\label{Section4}
In this paper, we study new classes of set-valued maps that admit set-valued selections approximable in the sense of Cellina. 
In particular, we replace classical (semi)continuity assumptions with suitable closed graph requirements, and we replace compactness of the closure of the range with suitable localized properties. 
We give sufficient conditions for these properties and show that the resulting framework accommodates a broader class of set-valued maps.
On this basis, we also construct a degree function on a new domain and illustrate the construction with a simple example.
However, this is only a first approach:
a natural next step is to apply this framework, in its full generality, to more challenging differential inclusions and equilibrium problems.

\section*{Acknowledgements}
The authors are members of the Gruppo Nazionale per l'Analisi Matematica, la Probabilit\`a e le loro Applicazioni (GNAMPA) of the Istituto Nazionale di Alta Matematica (INdAM).
G.~Infante is also a member of the UMI Group TAA and of the ``The Research Italian network on Approximation (RITA)''.

\section*{Funding}
The authors have been partially supported by the Gruppo Nazionale per l'Analisi Matematica,
la Probabilità e le loro Applicazioni (GNAMPA-INdAM).

\section*{Conflicts of interest}
The authors declare no conflict of interest.

\section*{Contribution statement}
All authors contributed equally to this manuscript.

\section*{AI disclosure}
During the revision of this manuscript,
ChatGPT (OpenAI) was used to assist in checking mathematical
arguments and estimates, identifying potential logical and
notational inconsistencies, and improving the clarity of
the presentation. All AI-assisted suggestions were critically
assessed and the mathematical content independently verified
by the authors, who take full responsibility for the final
version of the manuscript.


\end{document}